\documentclass{amsart}
\usepackage{amsmath,amssymb,amsthm,mathtools}
\usepackage[colorlinks=true,linkcolor=blue,citecolor=blue,urlcolor=blue]{hyperref}

\newtheorem{theorem}{Theorem}[section]
\newtheorem{proposition}[theorem]{Proposition}
\newtheorem{lemma}[theorem]{Lemma}
\newtheorem{corollary}[theorem]{Corollary}
\theoremstyle{definition}
\newtheorem{definition}[theorem]{Definition}
\newtheorem{example}[theorem]{Example}
\theoremstyle{remark}
\newtheorem{remark}[theorem]{Remark}

\newcommand{\Qp}{\mathbf Q_p}
\newcommand{\bQp}{\overline{\mathbf Q}_p}

\newcommand{\Qph}{\mathbf{Q}_{p^h}}
\newcommand{\Zp}{\mathbf Z_p}
\newcommand{\Zph}{\mathbf{Z}_{p^h}}
\newcommand{\Fp}{\mathbf F_p}
\newcommand{\Fq}{\mathbf F_q}
\newcommand{\cO}{\mathcal O}
\newcommand{\Qcur}{\widehat{\Qp^{\mathrm{ur}}}}
\newcommand{\Gal}{\operatorname{Gal}}
\newcommand{\End}{\operatorname{End}}
\newcommand{\Lie}{\operatorname{Lie}}
\newcommand{\Frob}{\operatorname{Frob}}
\newcommand{\id}{\mathrm{id}}
\newcommand{\vht}{\operatorname{vht}}
\newcommand{\Fr}{\operatorname{Fr}}
\newcommand{\Aut}{\operatorname{Aut}}
\newcommand{\Hom}{\operatorname{Hom}}

\title[Unramified CM formal groups]{Two-dimensional formal groups over $\mathbf Z_p$ with unramified complex multiplication}
\author[R.~Abdellatif]{Ramla Abdellatif}
\address{Laboratoire Ami\'enois de Math\'ematique Fondamentale et Appliqu\'ee,
Universit\'e de Picardie Jules Verne, 33 rue Saint-Leu, 80039 Amiens Cedex 1,
France}
\email{ramla.abdellatif@math.cnrs.fr}
\author[M.~Barcau]{Mugurel Barcau}
\address{Simion Stoilow Institute of Mathematics of the Romanian Academy,
21 Calea Grivitei Street, 010702 Bucharest, Romania}
\email{mugurel.barcau@imar.ro}
\author[V.~Pasol]{Vicentiu Pasol}
\address{Simion Stoilow Institute of Mathematics of the Romanian Academy,
21 Calea Grivitei Street, 010702 Bucharest, Romania}
\email{vicentiu.pasol@imar.ro}
\author[M.~A.~Sarkar]{Mabud Ali Sarkar}
\address{Department of Mathematics, Darjeeling Hills University,
Darjeeling-734313, India}
\email{mabudji@gmail.com}
\date{}
\makeatletter
\@namedef{subjclassname@2020}{\textup{2020} Mathematics Subject Classification}
\makeatother

\begin{document}

\begin{abstract}
Let $p$ be an odd prime and let $F/\mathbf Z_p$ be a two-dimensional formal group of finite height $h$. Assume that $F$ has integral complex multiplication by the maximal order of the unramified extension $K/\mathbf Q_p$ of degree $h$. For a CM type with trivial stabilizer, the geometric endomorphism algebra of $F$ is shown to be exactly $K$. It follows that, after relabelling the CM action, the action is defined over $\mathcal O_K$ and arithmetic Frobenius acts on it through the Frobenius of $K/\mathbf Q_p$. For each such CM type, the formal groups are classified, up to isomorphism over $\mathbf Z_p$, by a unit $\varepsilon\in\mathbf Z_p^\times$. Each class has an explicit sparse representative $F_{r,\varepsilon}$ obtained from the Abdellatif--Sarkar functional equations. The torsion fields of these representatives are determined by local CM reciprocity. For a CM type with nontrivial stabilizer, the height is even,
say $h=2d$. Over the completion of the maximal unramified extension, the endomorphism algebra becomes $M_2(K_0)$, where $K_0/\mathbf Q_p$ is unramified of degree $d$, and the descent problem becomes matrix-valued: the forms over $\mathbf Z_p$ are classified by matrices $C\in\mathrm{GL}_2(\mathcal O_{K_0})$ up to semilinear conjugation. The norm $N(C)=C\sigma(C)\cdots\sigma^{d-1}(C)$, $\sigma$ being the Frobenius, is the matrix of the Frobenius of $K_0$ on the Tate module. A form has complex multiplication by $\mathcal O_K$ if and only if some power of $N(C)$ is scalar, or $d$ is odd and the commutant of $N(C)$ in $M_2(\mathcal O_{K_0})$ is isomorphic to $\mathcal O_K$; its geometric endomorphism algebra is $M_2(K_0)$ in the first case and $K$ otherwise. The torsion fields of all forms are described through $N(C)$.
\end{abstract}

\maketitle

\section{Introduction}
Let $p$ be an odd prime and $K=\Qph$ the unramified extension
of $\Qp$ of degree $h$, with ring of integers $\cO=\Zph$.
Put $q=p^h$, and denote by $\sigma$ the arithmetic Frobenius
of $\Qp^{\mathrm{ur}}/\Qp$, as well as its restriction to $K$.

The aim of this paper is to classify, up to isomorphism over
$\Zp$, the two-dimensional formal groups $F/\Zp$ of height $h$
with integral CM by $\cO$ in the sense of
Definition~\ref{def:CM}, and to determine their torsion fields.

After relabelling, the CM type of such an $F$ is
\[
      \Phi_r=\{\id,\sigma^r\},\qquad 1\le r\le h/2
\]
(Definition~\ref{def:CMtype}). Its stabilizer in $\Gal(K/\Qp)$ is trivial if $2r\ne h$, and of order two if $2r=h$.

For $1\le r<h/2$ put $h_2=r$ and $h_1=h-r$. For $\varepsilon\in\Zp^\times$ let $F_{r,\varepsilon}$ be the formal group over $\Zp$ (Theorem~\ref{thm:sparse}) with normalized logarithm
\begin{align*}
\Lambda_{r,\varepsilon,1}(X,Y)
 &=X+\sum_{k\ge1}\frac{\varepsilon^{-k}}{p^{2k}}X^{p^{kh}}
   +\sum_{k\ge0}\frac{\varepsilon^{-(k+1)}}{p^{2k+1}}Y^{p^{h_1+kh}},\\
\Lambda_{r,\varepsilon,2}(X,Y)
 &=Y+\sum_{k\ge1}\frac{\varepsilon^{-k}}{p^{2k}}Y^{p^{kh}}
   +\sum_{k\ge0}\frac{\varepsilon^{-k}}{p^{2k+1}}X^{p^{h_2+kh}}.
\end{align*}
This logarithm is the solution of the functional equations~\eqref{eq:twisted-rec}, and the integrality of $F_{r,\varepsilon}$ follows from the functional-equation lemma of Hazewinkel \cite{HazBook,HazFEL}. For $\varepsilon=1$ these are the functional equations~\eqref{eq:AS-rec}, and $F_{r,1}$ is the group $F_0$ of Section~\ref{sec:AS}; for coprime $h_1,h_2$ these equations and this group are those of Abdellatif and Sarkar \cite[Proposition~3.3 and Definition~3.4]{AS}.

\begin{theorem}\label{thm:intro-classification}
Let $F/\Zp$ be two-dimensional of height $h$ with integral CM by $\cO$. Assume that its CM type has trivial stabilizer. Then there are unique
\[
       1\le r<h/2,\qquad \varepsilon\in\Zp^\times,
\]
such that
\[
       F\simeq_{\Zp}F_{r,\varepsilon}.
\]
\end{theorem}

The integer $r$ is determined by the vector height, $\vht(F)=\{r,h-r\}$ (Definition~\ref{def:vector-height} and Remark~\ref{rem:vht}). The unit $\varepsilon$ is the value at Frobenius of the Tate character. Let $r_K\colon K^\times\to G_K^{\mathrm{ab}}$ be the arithmetic Artin map, and put $\Frob_K=r_K(p)$. For a labelling $\iota$ of type $\Phi_r$, the group $G_K$ acts on the free rank-one $\cO$-module $T_pF$ through a character $\rho_F\colon G_K\to\cO^\times$, and
\[
      \varepsilon=\rho_F(\Frob_K)
\]
(Theorems~\ref{thm:sparse} and~\ref{thm:fixed-type-classification}). The isomorphism classes corresponding to $\varepsilon\in\mu_{p-1}$ are represented by linear twists
of $F_{r,1}$ (Remark~\ref{rem:teichmuller}).

A key step in the proof of Theorem~\ref{thm:intro-classification}
is the determination of the geometric endomorphism algebra of $F$. Let $\Phi=\Phi_r$ with $2r\ne h$. Its reflex field is $K$, and its reflex norm \cite[Definition~3.7.2.5]{CCO} is the homomorphism
\[
      R_\Phi\colon K^\times\longrightarrow K^\times,\qquad R_\Phi(x)=x\sigma^{h_1}(x)
\]
(see \eqref{eq:reflex-norm}); put $H=R_\Phi(\cO^\times)\subset\cO^\times$. Over any finite extension over which the CM action is defined, the image of inertia acting on $T_pF$ is an open subgroup of $H$ (Lemma~\ref{lem:open-inertia}, by \cite[Corollary~3.7.9]{CCO}), and every open subgroup of $H$ generates $K$ over $\Qp$ (Lemma~\ref{lem:H-generates-K}). By a theorem of Tate \cite{Tate}, and \cite[Theorem~1.4.5.1]{CCO}, it follows that
\[
      \End^0_{\cO_{\bQp}}(F)=K,\qquad \End_{\cO_{\bQp}}(F)=\cO
\]
(Theorem~\ref{thm:rigidity}). Hence the CM action is defined over $\cO$, and
\[
       \varphi\bigl(\iota(a)\bigr)=\iota\bigl(\sigma(a)\bigr),
       \qquad a\in\cO,
\]
where $\varphi$ applies $\sigma$ to the coefficients of power series (Definition~\ref{def:varphi} and Corollary~\ref{cor:CM-descends}). In Definition~\ref{def:CM}, integral CM means that $\cO$ acts
faithfully on $F$ over the ring of integers of some finite
extension of $\Qp$. The preceding argument shows that this
action descends to $\cO$ and satisfies the displayed
Frobenius relation. 

Let $\Qcur$ be the completion of $\Qp^{\mathrm{ur}}$. By \cite[Proposition~3.7.4(1)]{CCO} (Theorem~\ref{thm:CCO-geometric}), $F$ and $F_{r,1}$ are $\cO$-linearly isomorphic over $\cO_{\Qcur}$. The isomorphism class over $\Zp$ of a labelled pair of type $\Phi_r$ is therefore determined by the class of an element $c\in\cO^\times$ modulo $c\sim b^{-1}c\sigma(b)$; the norm $N_{K/\Qp}$ maps these classes bijectively onto $\Zp^\times$ (Proposition~\ref{prop:descent-classes}), and the norm of the class of $F$ is $\rho_F(\Frob_K)$ (Lemma~\ref{lem:rho-frob-eps}). Every class occurs, since $\rho_{r,\varepsilon}(\Frob_K)=\varepsilon$ (Theorem~\ref{thm:sparse}).

The Tate character of $F_{r,\varepsilon}$ is
\begin{equation}\label{eq:intro-reciprocity}
 \rho_{r,\varepsilon}\bigl(r_K(p^a u)\bigr)
   =\varepsilon^a\bigl(u\sigma^{h_1}(u)\bigr)^{-1},
 \qquad a\in\mathbf Z,\quad u\in\cO^\times
\end{equation}
(Theorem~\ref{thm:torsion-recip}). For a one-dimensional Lubin--Tate group over $\cO$ attached to the uniformizer $p$ \cite{LT}, the CM type is $\{\id\}$, the reflex norm is the identity, and the character of the Tate module satisfies $\rho(r_K(u))=u^{-1}$ for $u\in\cO^\times$ \cite[proof of Lemma~3.7.7]{CCO}; the image of inertia is $\cO^\times$. For $F_{r,\varepsilon}$ the image of inertia is the smaller group $H$ (Theorem~\ref{thm:CM-inertia}), so the torsion tower of $F_{r,\varepsilon}$ is not of Lubin--Tate size. Let $d=\gcd(h_1,h_2)$ and $m=h/d$. Then $H$ has index $2$ in $\cO^\times$ if $m$ is odd, and $\Zp$-rank $h-d<h$ if $m$ is even (\eqref{eq:H-decomp}, Lemma~\ref{lem:one-plus-tau} and Proposition~\ref{prop:H-structure}).

\begin{theorem}\label{thm:intro-torsion}
Let $\varepsilon\in\Zp^\times$ and $n\ge1$, and let
$\bar\varepsilon\in\Fp^\times$ be the reduction of $\varepsilon$.
The field $K(F_{r,\varepsilon}[p^n])$ is the class field of
\[
   \bigl\{p^au:\ a\in\mathbf Z,\ u\in\cO^\times,\
   \varepsilon^aR_\Phi(u)^{-1}\in1+p^n\cO\bigr\},
\]
and
\begin{multline*}
\Gal\bigl(K(F_{r,\varepsilon}[p^n])/K\bigr)\\
\simeq
\begin{cases}
 C_{(q-1)/2}\times C_{p^{n-1}}^{\,h},
   &m\text{ odd and }(h\text{ even or }\bar\varepsilon\text{ a square}),\\
 C_{q-1}\times C_{p^{n-1}}^{\,h},
   &h\text{ odd and }\bar\varepsilon\text{ a nonsquare},\\
 C_{(q-1)/(p^d+1)}\times C_{p^{n-1}}^{\,h-d},
   &m\text{ even},
\end{cases}
\end{multline*}
where $C_k$ denotes a cyclic group of order $k$.
If $h$ is even or $\bar\varepsilon$ is a square, the extension
$K(F_{r,\varepsilon}[p^\infty])/K$ is totally ramified;
otherwise its maximal unramified subextension is quadratic.
\end{theorem}

Theorem~\ref{thm:intro-torsion} combines Theorem~\ref{thm:torsion-recip} and Corollaries~\ref{cor:Galois-groups} and~\ref{cor:unramified-part}.

Let $h=2d$ be even, $K_0=\mathbf Q_{p^d}$, $\cO_0=\mathbf Z_{p^d}$, and let $\sigma_0$ be the arithmetic Frobenius of $K_0/\Qp$. The type $\{\id,\sigma^d\}$ has stabilizer $\{1,\sigma^d\}$ and reflex field $K_0$. Let $F^{\mathrm{sp}}$ be the group $F_0$ of Section~\ref{sec:AS} with $h_1=h_2=d$; its geometric endomorphism algebra is $M_2(K_0)$ (equation~\eqref{eq:split-end}), and in the descent the element $c\in\cO^\times$ is replaced by a matrix $C\in\mathrm{GL}_2(\cO_0)$. Let $\eta\in\bQp$ satisfy $\eta^{p^d-1}=-1$, and put $\Frob_{K_0}=r_{K_0}(p)$, where $r_{K_0}$ is the arithmetic Artin map of $K_0$.

\begin{theorem}\label{thm:intro-equal}\leavevmode
\begin{enumerate}
\item $F^{\mathrm{sp}}\simeq_{\Zp}F_+\times F_-$, where $F_\pm$ is one-dimensional of height $d$ with integral CM by $\cO_0$ and $[p]_{\overline F_\pm}(T)=\pm T^{p^d}$. Moreover $F_+\simeq F_-$ over $\cO$.
\item The formal groups over $\Zp$ which become isomorphic to $F_+\times F_+$ over $\cO_{\Qcur}$, among which are all formal groups over $\Zp$ with integral CM of type $\{\id,\sigma^d\}$, are classified up to isomorphism over $\Zp$ by the matrices $C\in\mathrm{GL}_2(\cO_0)$ modulo $C\sim B^{-1}C\sigma_0(B)$, $B\in\mathrm{GL}_2(\cO_0)$. The class of $F^{\mathrm{sp}}$ is that of $\operatorname{diag}(1,\eta^{p-1})$, and $N_{K_0/\Qp}(\eta^{p-1})=-1$.
\item Let $G$ be such a group, with class $C$, and put $N(C)=C\sigma_0(C)\cdots\sigma_0^{d-1}(C)$. Then $T_pG$ is free of rank two over $\cO_0$, the centre of $\End_{\cO_{\Qcur}}(G)$, and $\Frob_{K_0}$ acts on it, in a suitable basis, by $N(C)$. The group $G$ has integral CM by $\cO$ if and only if some power of $N(C)$ is scalar, or the commutant of $N(C)$ in $M_2(\cO_0)$ is isomorphic to $\cO$; the second condition requires $d$ odd. If some power of $N(C)$ is scalar, then $\End^0_{\cO_{\bQp}}(G)\simeq M_2(K_0)$; otherwise $\End_{\cO_{\bQp}}(G)$ is isomorphic to the commutant of $N(C)$, and consists of endomorphisms defined over $\cO_0$.
\item For $n\ge1$, the group $\Gal\bigl(K(G[p^n])/K\bigr)$ is isomorphic to the subgroup of $\mathrm{GL}_2(\cO_0/p^n\cO_0)$ generated by the scalars and the reduction of $N(C)^2$; its inertia subgroup is the group of scalars. For $G=F^{\mathrm{sp}}$ one has $N(C)^2=I_2$, and
\[
   \Gal\bigl(K(F^{\mathrm{sp}}[p^n])/K\bigr)\simeq(\cO_0/p^n\cO_0)^\times.
\]
\end{enumerate}
\end{theorem}

Theorem~\ref{thm:intro-equal} combines Propositions~\ref{prop:split}, \ref{prop:split-descents}, \ref{prop:split-CM} and~\ref{prop:split-torsion-forms}, Theorem~\ref{thm:split-torsion} and Corollary~\ref{cor:split-CM}. Together with Theorem~\ref{thm:intro-classification}, it classifies the two-dimensional formal groups over $\Zp$ of height $h$ with integral CM by $\cO$: each is isomorphic over $\Zp$ to a unique $F_{r,\varepsilon}$, or to a form of $F_+\times F_+$ with a unique class $C$ satisfying the condition of~(3); conversely, all these groups have such CM (Corollary~\ref{cor:complete-classification}). In both cases the parameter is read off from Frobenius: it is the unit $\varepsilon=\rho_F(\Frob_K)$ for a type with trivial stabilizer, and the matrix $N(C)$ of $\Frob_{K_0}$ on $T_pG$ for the type $\{\id,\sigma^d\}$. For a type with trivial stabilizer the geometric endomorphism algebra is always $K$; for the type $\{\id,\sigma^d\}$ it is $M_2(K_0)$, or $K$, the latter only for $d$ odd. The classification of the $\Zp$-forms of a fixed group over $\cO_{\Qcur}$ is a computation in Galois descent (Propositions~\ref{prop:descent-classes} and~\ref{prop:split-descents}); the content of Theorems~\ref{thm:intro-classification} and~\ref{thm:intro-equal} lies in the invariants $\varepsilon$ and $N(C)$, read off from Frobenius, in the explicit representatives, and, for the type $\{\id,\sigma^d\}$, in the criterion for complex multiplication by $\cO$. 
Formal groups of finite height over $\Zp$ are the connected
$p$-divisible groups over $\Zp$ \cite[Example~1.4.3.6]{CCO}; as $p$
is odd, the category of $p$-divisible groups over $\Zp$ is
equivalent to that of Breuil--Kisin modules of height at most
one \cite[Theorem~0.4]{Kisin} and \cite[Corollary~2.2.22]{Kis2}.
This classification is not used here.

The condition in~(3) is explicit. By Lang's theorem \cite{Lang} and successive approximation, $C=g^{-1}\sigma(g)$ with $g\in\mathrm{GL}_2(\cO_{\Qcur})$. Then $y=\sigma^d(g)g^{-1}$ lies in $\mathrm{GL}_2(\Zp)$ and is conjugate to $N(C)$ over $\cO_{\Qcur}$. For $\mathrm{GL}_1$, $\cO$ and $\sigma$ in place of $\mathrm{GL}_2$, $\cO_0$ and $\sigma_0$, the same construction gives the norm $N_{K/\Qp}$ of the non-split case; for $\mathrm{GL}_2$ it is an integral form of the norm map of Shintani descent \cite[\S1.1]{Deshpande} (Proposition~\ref{prop:split-explicit}). Put $\Delta=(\operatorname{tr}y)^2-4\det y$, and let $j$ be the largest integer such that $y$ is scalar modulo $p^j$, with $j=\infty$ if $y$ is scalar. Then $G$ has integral CM by $\cO$ if and only if $y$ is scalar, or $(\operatorname{tr}y)^2=(2+\zeta+\zeta^{-1})\det y$ for a root of unity $\zeta\ne1$, or $y$ is nonscalar, $d$ is odd and $\Delta=p^{2j}u$ for a nonsquare unit $u\in\Zp^\times$ (Corollary~\ref{cor:split-CM}). In the last case $y$ is conjugate to the matrix of multiplication by some $\alpha\in\mathbf Z_{p^2}^\times\smallsetminus\Zp$ on $\mathbf Z_{p^2}$; unless some power of $y$ is scalar, the geometric endomorphism ring of $G$ is then $\cO$, as for non-split type (Theorem~\ref{thm:rigidity}), and it is defined over the ring of integers $\cO_0$ of the reflex field. Whether $G$ has CM depends on $j$, and not only on the characteristic polynomial of $y$.

In dimension one, following Honda's work \cite{Honda} on commutative formal groups, Cox \cite[Theorem~3.6.1]{Cox} further classified the formal $\Zp$-modules of height $h$ over $\Zp$, up to strict isomorphism, by the Eisenstein polynomials of degree $h$ over $\Zp$; the polynomial is the minimal polynomial of the $p$-power Frobenius of the special fibre \cite[Remark~3.6]{Kiyohara}. For $\pi\in p\Zp^\times$, a Lubin--Tate group of $K$ attached to $\pi$ may be chosen over $\Zp$, with $\cO$ acting over $\cO$; its polynomial is $X^h-\pi$, and the Galois group of its torsion tower over $\Qp$ is $\cO^\times\rtimes\Gal(K/\Qp)$ \cite[Lemmas~8.2 and~8.3, and \S8.2]{Kiyohara}. The groups $F_\pm$ of Theorem~\ref{thm:intro-equal} are of this kind for $K_0$, attached to $p$ and to $-p$.

Chai, Conrad and Oort construct, for every $p$-adic CM type, a CM $p$-divisible group over the ring of integers of the reflex field \cite[Proposition~3.7.3(1)]{CCO}; it is obtained from an abelian variety with complex multiplication \cite[\S3.7.10]{CCO}. Over the ring of integers of a finite extension of $W(k)[1/p]$, $k$ algebraically closed, two $p$-divisible groups with integral actions of the same CM type are isomorphic \cite[Proposition~3.7.4(1)]{CCO}, and the Galois character is given on inertia by the reflex norm \cite[Corollary~3.7.9]{CCO}. For coprime $h_1,h_2$, Abdellatif and Sarkar construct $F_0$ \cite[Definition~3.4]{AS}, prove that the extension of $K$ generated by its torsion points is abelian \cite[Theorem~5.2]{AS}, and treat the first layer $K(F_0[p])/K$ when moreover $h$ is odd and $h_1,h_2>1$ \cite[Theorems~5.5 and~5.6]{AS}.

A construction by functional equations in every dimension is due to Matson \cite{Matson}. Let $E/\Qp$ be finite, $\pi$ a uniformizer of $E$, $q_E=|\cO_E/\pi\cO_E|$, and
\[
   \Psi=\bigl(x_{j_1}^{q_E^{t_1}},\dots,x_{j_g}^{q_E^{t_g}}\bigr),
\]
where the graph $i\mapsto j_i$ on $\{1,\dots,g\}$ is connected. There is a $g$-dimensional formal group $F_{\pi,\Psi}$ over $\cO_E$, with logarithm $\lambda$, such that $[\pi]=\lambda^{-1}\circ\pi\lambda$ has coefficients in $\cO_E$ and $[\pi]\equiv\Psi\pmod{\pi}$, and with complex multiplication by $\cO_L$, where $L/E$ is unramified of degree $\sum t_i$, the sum over the indices $i$ of the cycle of the graph \cite[Theorem~3.2.5]{Matson}; in \cite{Matson}, $[\pi]$ is written $[\iota(\pi)]_F$, where $\iota$ is the embedding type and $\iota(\pi)=\pi I_g$.

If the graph is a cycle, $L(F_{\pi,\Psi}[\pi^n])/L$ is abelian, with Galois group contained in $(\cO_L/\pi^n\cO_L)^\times$ \cite[Theorem~3.2.7]{Matson}. For $E=\Qp$, $g=2$ and $\Psi=(Y^{p^{h_1}},X^{p^{h_2}})$, one has $F_{p,\Psi}=F_{r,1}$ and $F_{pu,\Psi}\simeq_{\Zp}F_{r,u^2}$ for $u\in\Zp^\times$ (Remark~\ref{rem:matson}). The groups $F_{r,\varepsilon}$ with $\varepsilon\notin(\Zp^\times)^2$, the uniqueness in Theorem~\ref{thm:intro-classification}, the Galois groups in Theorem~\ref{thm:intro-torsion}, apart from the case of \cite[Theorem~5.6]{AS}, and Theorem~\ref{thm:intro-equal} are obtained here. Theorem~\ref{thm:rigidity}, Corollary~\ref{cor:CM-descends} and the results of Section~\ref{sec:descent} extend to the setting of \cite{Matson} (Remarks~\ref{rem:general-rigidity} and~\ref{rem:general-descent}).

Section~\ref{sec:AS} recalls the Abdellatif--Sarkar group and fixes the notions of integral CM and of CM type. Section~\ref{sec:rigidity} determines the geometric endomorphism algebra for non-split type, and the action of Galois on it. Section~\ref{sec:classification} determines the Tate character, classifies the $\Zp$-forms and proves Theorem~\ref{thm:intro-classification}. Section~\ref{sec:torsion} determines the torsion fields and proves Theorem~\ref{thm:intro-torsion}. Section~\ref{sec:equal-height} treats the equal-height case and proves Theorem~\ref{thm:intro-equal}.

\section{The Abdellatif--Sarkar formal group and its CM type}\label{sec:AS}

This section recalls the Abdellatif--Sarkar group $F_0$, which serves as reference object throughout, and fixes the notions of integral CM and of CM type.

Throughout this section let $h_1,h_2$ be positive integers, put $h=h_1+h_2$, and set $q=p^h$. Abdellatif and Sarkar define a logarithm $L_0=(L_{0,1},L_{0,2})$ by
\begin{equation}\label{eq:AS-rec}
  L_{0,1}=X+\frac1p L_{0,2}^{[h_1]},\qquad
  L_{0,2}=Y+\frac1p L_{0,1}^{[h_2]},
\end{equation}
where, for a power series $M$ in $X,Y$ and $r\ge0$,
\[
   M^{[r]}(X,Y)=M(X^{p^r},Y^{p^r});
\]
this notation is used throughout the paper.
Iteration gives
\begin{align}
L_{0,1}(X,Y)
 &=X+\sum_{k\ge1}\frac{X^{p^{kh}}}{p^{2k}}
   +\sum_{k\ge0}\frac{Y^{p^{h_1+kh}}}{p^{2k+1}},\label{eq:L01}\\
L_{0,2}(X,Y)
 &=Y+\sum_{k\ge1}\frac{Y^{p^{kh}}}{p^{2k}}
   +\sum_{k\ge0}\frac{X^{p^{h_2+kh}}}{p^{2k+1}}.\label{eq:L02}
\end{align}
The multidimensional functional-equation lemma gives a formal group law
\[
   F_0(\mathbf X,\mathbf Y)
      =L_0^{-1}\bigl(L_0(\mathbf X)+L_0(\mathbf Y)\bigr)
\]
over $\Zp$ \cite[Proposition~3.3 and Definition~3.4]{AS}. Its reduction satisfies
\begin{equation}\label{eq:pseries-modp}
   [p]_{\overline F_0}(X,Y)
      =\bigl(Y^{p^{h_1}},X^{p^{h_2}}\bigr),
\end{equation}
and $F_0$ has height $h$ \cite[Proposition~3.6 and Remark~3.7]{AS}.

\begin{definition}\label{def:vector-height}
Let $F/\Zp$ be a two-dimensional formal group of finite height $h$, and let $\overline F$ be its reduction modulo $p$. The \emph{Frobenius exponent} is the largest $a$ for which the multiplication-by-\(p\) endomorphism admits a factorization
\[
     [p]_{\overline F}=\beta\circ\Fr^a,
     \qquad \Fr^a(X,Y)=(X^{p^a},Y^{p^a}),
\]
where $\beta \in \operatorname{End}_{\Fp}(\overline F)$.
The vector height is
\[
      \vht(F)=\{a,h-a\}.
\]
\end{definition}

The iterated Frobenius factorization of homomorphisms with no linear term follows from Hazewinkel's Frobenius factorization criterion \cite[Chapter~IV, (18.3.1) and Remark~(18.3.9)]{HazBook}. Equation~\eqref{eq:pseries-modp} gives
\[
      \vht(F_0)=\{h_1,h_2\}.
\]

The geometric CM notion used below is the following.

\begin{definition}\label{def:CM}
Let $F$ be a commutative formal group of finite height $h$, defined over the ring of integers $\cO_E$ of a finite extension $E/\Qp$. Let $K/\Qp$ be a finite extension of degree $h$, with ring of integers $\cO_K$.

An \emph{integral $\cO_K$-CM structure} on $F$ is an injective $\Zp$-algebra homomorphism
\[
       \iota\colon\cO_K\hookrightarrow
       \End_{\cO_{\bQp}}(F).
\]
The pair $(F,\iota)$ is called a labelled $\cO_K$-CM formal group. One says that $F$ has CM by $\cO_K$ if such a structure exists.
\end{definition}

Here
\[
 \End_{\cO_{\bQp}}(F)
   =\varinjlim_{L/E}\End_{\cO_L}(F_{\cO_L}),
\]
where $L/E$ runs over finite extensions. Its elements are the \emph{geometric endomorphisms} of $F$. For each coefficient ring $R$ used below, put $\End^0_R(F)=\End_R(F)\otimes_{\Zp}\Qp$; for $R=\cO_{\bQp}$ this is the \emph{geometric endomorphism algebra}, whose elements are the \emph{geometric rational endomorphisms}.

In characteristic zero an endomorphism is determined by its linear term via the formal logarithm. By definition, every geometric endomorphism is defined over a finite extension. A common finite field of definition exists because the geometric endomorphism ring embeds in $\End_{\Zp}(T_pF)$ and is finitely generated over $\Zp$. See \cite[\S3.7.1]{CCO}, and compare \cite[Chapter~IV, \S18]{HazBook}.

The $\cO_K$-action induces a faithful action on $\Lie(F)$ after base change to $\cO_L$, for $L$ large. Since $T_pF$ has $\Zp$-rank $h=[K:\Qp]$, it is free of rank one over $\cO_K$ \cite[Lemma~3.7.1.1]{CCO}.

\begin{definition}\label{def:CMtype}
Let $(F,\iota)$ be a labelled $\cO_K$-CM formal group, and let $G=F[p^\infty]$ be the associated $p$-divisible group. The \emph{labelled CM type} $\Phi(F,\iota)$ is the subset of $\Hom_{\Qp}(K,\bQp)$ consisting of the embeddings through which $\cO_K$ acts on $\Lie(G)=\Lie(F)$. Equivalently, it is the CM type of the $\cO_K$-linear $p$-divisible group $(G,\iota)$ in the sense of \cite[Lemma~3.7.1.3 and the paragraph following it]{CCO}.
\end{definition}

If $\tau\in\Aut_{\Qp}(K)$, then
\[
     \Phi(F,\iota\circ\tau)=\Phi(F,\iota)\circ\tau.
\]
Thus forgetting the labelling replaces the labelled type by its $\Aut_{\Qp}(K)$-orbit.

Assume now that $K=\Qph$ is unramified and write $\cO=\Zph$. For $\zeta\in\mu_{q-1}$, the calculation in \cite[Theorem~5.2]{AS} gives
\begin{equation}\label{eq:teich-action}
    [\zeta]_{F_0}(X,Y)
       =\bigl(\zeta X,\sigma^{h_2}(\zeta)Y\bigr).
\end{equation}
Together with the scalar $\Zp$-action, these endomorphisms generate an integral $\cO$-action after base change to $\cO$. Its tangent representation is
\begin{equation}\label{eq:tangent-action}
  a\longmapsto
  \begin{pmatrix}
      a&0\\0&\sigma^{h_2}(a)
  \end{pmatrix}.
\end{equation}
Let $\iota_0$ denote this CM structure. Then
\[
      \Phi(F_0,\iota_0)=\{\id,\sigma^{h_2}\}.
\]
Relabelling by $\sigma^j$ gives the orbit
\[
  [\Phi(F_0,\iota_0)]
   =\bigl\{\{\sigma^j,\sigma^{j+h_2}\}:j\in\mathbf Z/h\mathbf Z\bigr\}.
\]
The representatives containing $\id$ are $\{\id,\sigma^{h_2}\}$ and $\{\id,\sigma^{h_1}\}$. Hence the vector height determines the unlabelled CM type, while $\iota_0$ fixes an orientation; for an arbitrary $F$ see Remark~\ref{rem:vht}.

The following terminology is used from Section~\ref{sec:rigidity} on.

\begin{definition}\label{def:non-split}
A two-dimensional unramified CM type
\[
\Phi_r=\{\mathrm{id},\sigma^r\}
\]
is called \emph{non-split} if its stabilizer in
\(\operatorname{Gal}(K/\mathbf Q_p)\) is trivial.
Equivalently,
\[
2r\not\equiv 0 \pmod h.
\]
\end{definition}

\section{Geometric CM and rigidity}\label{sec:rigidity}

This section proves that, for a non-split type, the geometric endomorphism algebra is the CM field (Theorem~\ref{thm:rigidity}). Consequently the CM action is defined over $\cO$ and compatible with Frobenius, which is what the descent of Section~\ref{sec:classification} requires.

Let $G_0=F_0[p^\infty]$. Its Tate module is free of rank one over $\cO$:
\begin{equation}\label{eq:Tate-rank-one}
      T_pG_0\simeq\cO.
\end{equation}

The operator $\varphi$ of the descent condition and of Corollary~\ref{cor:CM-descends} is defined as follows.

\begin{definition}\label{def:varphi}
Let $\Qcur$ denote the completion of the maximal unramified extension $\Qp^{\mathrm{ur}}$ of $\Qp$, with ring of integers $\cO_{\Qcur}$; being isometric, $\sigma$ extends by continuity to $\Qcur$, and the extension is again denoted by $\sigma$. For a formal group endomorphism $f=(f_1,f_2)$ of $F$ defined over $\cO_{\Qcur}$, with
\[
  f_i=\sum_{j,k}c_{jk}^{(i)}X^jY^k\in\cO_{\Qcur}[[X,Y]],
\]
define
\[
  \varphi(f)\;:=\;\bigl(\sigma\!\cdot\! f_1,\,\sigma\!\cdot\! f_2\bigr),
  \qquad
  (\sigma\!\cdot\! f_i)(X,Y)\;:=\;\sum_{j,k}\sigma\!\bigl(c_{jk}^{(i)}\bigr)\,X^jY^k.
\]
The same formula defines $\varphi(f)$ for every power series, or vector of power series, with coefficients in $\cO_{\Qcur}$: homomorphisms, changes of variables, formal group laws. For $a\in\cO_{\Qcur}$ put $\varphi(a)=\sigma(a)$.
\end{definition}

One has $\varphi(f\circ g)=\varphi(f)\circ\varphi(g)$. If $F$ is defined over $\Zp$, then $\varphi(F)=F$, and $\varphi$ maps the endomorphisms of $F$ over $\cO_{\Qcur}$ into themselves.

The following theorem of Chai--Conrad--Oort is the main geometric input used below.

\begin{theorem}[Chai--Conrad--Oort]\label{thm:CCO-geometric}
Let $G_1$ and $G_2$ be $p$-divisible groups of height $[K:\Qp]$, each with an integral $\cO_K$-action of the same $p$-adic CM type. After base change to a complete discrete valuation ring with algebraically closed residue field over which both actions are defined, they are $\cO_K$-linearly isomorphic.
\end{theorem}

\begin{proof}
This is the integral assertion of \cite[Proposition~3.7.4(1)]{CCO}; there the base is the ring of integers of a finite extension of $W(k)[1/p]$, with $k$ algebraically closed.
\end{proof}

Over a complete local noetherian ring with residue characteristic $p$, connected $p$-divisible groups are equivalent to commutative formal Lie groups on which $[p]$ is an isogeny \cite[Example~1.4.3.6]{CCO}. Theorem~\ref{thm:CCO-geometric} therefore applies to formal groups of finite height.

The reflex field and the reflex norm of a \(p\)-adic CM type are those of
\cite[Definitions~3.7.2.3 and~3.7.2.5]{CCO}.
The reflex field \(E_\Phi\) is the fixed field of the stabilizer of
\(\Phi\) in \(\operatorname{Gal}(K/\mathbf Q_p)\), and
\[
R_\Phi\colon E_\Phi^\times\longrightarrow K^\times
\]
denotes the reflex norm (\(N_{\mu_\Phi}\) in
\cite[Definition~3.7.2.5]{CCO}).

In the present unramified two-dimensional situation, let
\[
\Phi=\{\id,\sigma^{h_2}\},\qquad h_1+h_2=h,
\]
be non-split. Then \(E_\Phi=K\), the reflex type is
\[
\Phi^\vee=\{\id,\sigma^{h_1}\},
\]
and hence, by \cite[Remarks~2.1.3.5 and~3.7.2.6]{CCO},
\begin{equation}\label{eq:reflex-norm}
       R_\Phi(x)=x\sigma^{h_1}(x).
\end{equation}
Put
\[
       H=R_\Phi(\cO^\times),\qquad \tau=\sigma^{h_1}.
\]

For a finite extension $L/\Qp$ inside $\bQp$, put
$G_L=\Gal(\bQp/L)$, and let $I_L=\Gal(\bQp/L^{\mathrm{ur}})\subseteq G_L$
be its inertia subgroup, where $L^{\mathrm{ur}}$ is the maximal unramified extension
of $L$. Let $r_L\colon L^\times\to G_L^{\mathrm{ab}}$ be the arithmetic Artin map,
normalized so that $r_L(\varpi)$ acts on $L^{\mathrm{ur}}$ as arithmetic Frobenius
for every uniformizer $\varpi$ of $L$.

\begin{lemma}\label{lem:open-inertia}
Let $(F,\iota)$ have type $\Phi$, and let $L/K$ be finite and large enough that
$\iota$ is defined over $L$. Then $G_L$ acts $\cO$-linearly on the free rank-one
$\cO$-module $T_pF$, and hence through a character
\[
   \rho_L\colon G_L\longrightarrow\Aut_{\cO}(T_pF)=\cO^\times ,
\]
and
\[
   \rho_L(I_L)=R_\Phi\bigl(N_{L/K}(\cO_L^\times)\bigr)
\]
is an open subgroup of $H$.
\end{lemma}

\begin{proof}
Local CM reciprocity gives, on $\cO_L^\times$,
\[
   \rho_L(r_L(u))=R_\Phi(N_{L/K}(u))^{-1};
\]
see \cite[Corollary~3.7.9]{CCO}. Since $N_{L/K}(\cO_L^\times)$ is open in $\cO^\times$, the inertia image is open in $H$.
\end{proof}

\begin{lemma}\label{lem:one-plus-tau}
Let $d=\gcd(h_1,h_2)$, $m=h/d$ and $W=(1+\tau)\cO$. If $m$ is odd, then $W=\cO$. If $m$ is even, then $W$ is a free $\Zp$-module of rank $h-d$, and $W\cap p^s\cO=p^sW$ for $s\ge0$.
\end{lemma}

\begin{proof}
The automorphism $\tau=\sigma^{h_1}$ has order $h/\gcd(h,h_1)=m$, and its fixed field is $\mathbf Q_{p^d}$. If $m$ is odd,
\[
 (1+\tau)(1-\tau+\cdots+\tau^{m-1})=1+\tau^m=2,
\]
and $2$ is a unit, $p$ being odd; hence $W=\cO$. Let $m$ be even. Then $2d$ divides $h$, and $h_1/d$ is odd, being prime to $m$. Let $\eta\in\bQp$ satisfy $\eta^{p^d-1}=-1$. As $2(p^d-1)$ divides $p^{2d}-1$, hence $q-1$, one has $\eta\in\mu_{q-1}$; moreover $\sigma^d(\eta)=\eta^{p^d}=-\eta$, whence $\tau(\eta)=-\eta$. The kernel of $1+\tau$ is therefore $\eta\,\mathbf Q_{p^d}$ on $K$, and $\bar\eta\,\mathbf F_{p^d}$ on $\cO/p\cO$. The first gives $\dim_{\Qp}(1+\tau)K=h-d$; thus $W$, a submodule of the free $\Zp$-module $\cO$, is free of rank $h-d$. Let $x,y\in\cO$ with $px=(1+\tau)y$. Then $\bar y\in\bar\eta\,\mathbf F_{p^d}$, so $y=\eta z+py'$ with $z\in\mathbf Z_{p^d}$ and $y'\in\cO$; as $(1+\tau)(\eta z)=0$, one gets $x=(1+\tau)y'\in W$. Thus $W\cap p\cO=pW$, and induction on $s$ gives $W\cap p^s\cO=p^sW$.
\end{proof}

\begin{lemma}\label{lem:H-generates-K}
Every open subgroup $U$ of $H$ generates $K$ over $\Qp$, that is, $\Qp[U]=K$.
\end{lemma}

\begin{proof}
On principal units,
\[
       \log H=p(1+\tau)\cO.
\]
Hence the $\Qp$-span of $\log(U\cap(1+p\cO))$ is $(1+\tau)K$. For $x\in1+p\cO$ the series for $\log x$ converges in the closed subalgebra $\Qp[x]$; hence the subfield $\Qp[U]$ of $K$ contains $(1+\tau)K$. Let $d$ and $m$ be as in Lemma~\ref{lem:one-plus-tau}. If $m$ is odd, $(1+\tau)K=K$. If $m$ is even, $\dim_{\Qp}(1+\tau)K=h-d$; since $h_1\ne h_2$, one has $m>2$, hence $h-d>h/2$, while every proper subfield of the cyclic extension $K/\Qp$ has degree at most $h/2$. In both cases $\Qp[U]=K$.
\end{proof}

\begin{theorem}\label{thm:rigidity}
Let $F/\Zp$ have integral CM of non-split type $\Phi$. Then
\[
       \End^0_{\cO_{\bQp}}(F)=K,
       \qquad
       \End_{\cO_{\bQp}}(F)=\cO.
\]
\end{theorem}

\begin{proof}
Let $u$ be a geometric rational endomorphism. Choose a finite extension $L/K$ over which both $u$ and $\iota$ are defined. Then $u$ commutes on $V_pF$ with the image of $G_L$, hence with an open subgroup of $H$ by Lemma~\ref{lem:open-inertia}. By Lemma~\ref{lem:H-generates-K}, it commutes with $K$.

The $K$-module $V_pF$ has rank one. Hence the centralizer of $K$ in $\End_{\Qp}(V_pF)$ is $K$ itself \cite[Appendix~III, no.~1]{WeilBNT}. Tate full faithfulness therefore gives $u\in K$  \cite[Theorem~4]{Tate}. This proves the first equality. The integral equality follows because an integral endomorphism preserves the lattice $T_pF\simeq\cO$.
\end{proof}

\begin{corollary}\label{cor:CM-descends}
Let $F/\Zp$ have integral CM of non-split type. After relabelling, write
\[
       \Phi=\{\id,\sigma^r\}.
\]
Then the CM action is defined over $\cO$, and
\begin{equation}\label{eq:automatic-descent}
       \varphi\bigl(\iota(a)\bigr)=\iota\bigl(\sigma(a)\bigr),
       \qquad a\in\cO.
\end{equation}
In a suitable $\cO$-basis of $\Lie(F_{\cO})$,
\[
       D\iota(a)=\operatorname{diag}(a,\sigma^r(a)).
\]
\end{corollary}

\begin{proof}
By Theorem~\ref{thm:rigidity}, Galois acts on the geometric endomorphism algebra $K$. Write
\[
       \gamma(\iota(a))=\iota(\alpha_\gamma(a)),
       \qquad \alpha_\gamma\in\Gal(K/\Qp).
\]
The type of the left side is $\gamma\Phi$, while that of the right side is $\Phi\circ\alpha_\gamma$. Since $\Phi$ has trivial stabilizer,
\[
       \alpha_\gamma=\gamma|_K.
\]
Thus $G_K$ fixes $\iota(\cO)$, and arithmetic Frobenius gives \eqref{eq:automatic-descent}. The diagonal form follows from the decomposition
\[
       \cO\otimes_{\Zp}\cO\simeq\prod_{j=0}^{h-1}\cO
\]
and the definition of the CM type.
\end{proof}

\begin{remark}\label{rem:vht}
The Frobenius exponent of Definition~\ref{def:vector-height} is unchanged by isomorphism and by extension of the residue field. Let $F/\Zp$ have integral CM of type $\{\id,\sigma^r\}$, and let $F_0$ be the Abdellatif--Sarkar group with $h_2=r$. By Theorem~\ref{thm:CCO-geometric}, $F$ and $F_0$ become isomorphic over a complete discrete valuation ring with algebraically closed residue field; hence so do their reductions. Therefore $\vht(F)=\{r,h-r\}$, and the vector height determines the unlabelled CM type.
\end{remark}

\begin{remark}\label{rem:general-rigidity}
Let $E/\Qp$ be finite, $L/E$ unramified of degree $f$, and $\sigma$ the Frobenius of $L/E$. Let $F$ be a formal group over $\cO_E$ of dimension $g$ with integral CM by $\cO_L$, whose type consists of $E$-embeddings, $\Phi=\{\sigma^j:j\in J\}$ with $J\subset\mathbf Z/f\mathbf Z$, and assume that no nonzero translation of $\mathbf Z/f\mathbf Z$ preserves $J$. Then $E_\Phi=L$ and $R_\Phi(x)=\prod_{j\in J}\sigma^{-j}(x)$ \cite[Remark~3.7.2.6]{CCO}. The proof of Theorem~\ref{thm:rigidity} applies, Lemma~\ref{lem:H-generates-K} being replaced by the following argument. Put $\theta=\sum_{j\in J}\sigma^{-j}\in\mathbf Z[\Gal(L/E)]$. The logarithm of an open subgroup $U$ of $R_\Phi(\cO_L^\times)$ spans $\theta L$ over $\Qp$; hence $\Qp[U]\supset\theta L$. As $\theta(1)=g$, $\theta L\supset E$; and $\sigma^k$ fixes $\theta L$ pointwise if and only if $\sigma^k\theta=\theta$, that is, $J+k=J$. Hence $\Qp[U]=L$, and $\End^0_{\cO_{\bQp}}(F)=L$. The argument of Corollary~\ref{cor:CM-descends}, with $\varphi$ defined by the Frobenius of $E^{\mathrm{ur}}/E$, shows that the CM action is defined over $\cO_L$ and that $\varphi(\iota(a))=\iota(\sigma(a))$. For $E=\Qp$ and $g=2$ the same argument may replace the dimension count in the proof of Lemma~\ref{lem:H-generates-K}.
\end{remark}

\section{Classification over \texorpdfstring{$\mathbf Z_p$}{Zp}}\label{sec:classification}

This section classifies the formal groups over $\Zp$ with non-split integral CM. The Tate character is computed first; the $\Zp$-forms are then parametrized by $\varepsilon\in\Zp^\times$ and represented by the sparse groups $F_{r,\varepsilon}$.

Throughout Sections~\ref{sec:classification} and~\ref{sec:torsion},
\[
       \Phi=\{\id,\sigma^{h_2}\},\qquad h_1\ne h_2.
\]

\subsection{The Tate character}\label{sec:tate}

The integral CM structure makes $T_pF$ a free rank-one
$\cO$-module. By Corollary~\ref{cor:CM-descends}, the CM action
is defined over $\cO$, so the action of $G_K$ on $T_pF$
is $\cO$-linear. It therefore defines a continuous character
\[
       \rho_F\colon G_K\longrightarrow\cO^\times.
\]
We use the arithmetic normalization of the local Artin map $r_K\colon K^\times\to G_K^{\mathrm{ab}}$ of
Section~\ref{sec:rigidity}, so that, by \cite[Chapter~III, Theorem~3.4(a)]{MilneCFT}, the restriction of $r_K(p)$ to $K^{\mathrm{ur}}$ is
arithmetic Frobenius, acting on the residue field by
$x\mapsto x^{p^h}$.

Put $\Frob_K=r_K(p)\in G_K^{\mathrm{ab}}$.
\begin{theorem}\label{thm:CM-inertia}
For $u\in\cO^\times$,
\begin{equation}\label{eq:inertia-recip}
       \rho_F(r_K(u))=R_\Phi(u)^{-1}.
\end{equation}
Hence
\[
       \rho_F(I_K)=H.
\]
\end{theorem}

\begin{proof}
The identity~\eqref{eq:inertia-recip} follows from
\cite[Corollary~3.7.9]{CCO}.
Local reciprocity identifies $\cO^\times$ with the image
of $I_K$ in $G_K^{\mathrm{ab}}$. Since $\rho_F$ factors
through $G_K^{\mathrm{ab}}$, one obtains
\[
   \rho_F(I_K)
   =\{\rho_F(r_K(u)):u\in\cO^\times\}
   =\{R_\Phi(u)^{-1}:u\in\cO^\times\}
   =H,
\]
where the last equality uses that
$H=R_\Phi(\cO^\times)$ is a subgroup of $\cO^\times$.
\end{proof}

The CM type determines the inertia character, but not the unramified factor. For $F_0$ the special fibre determines it.

\begin{proposition}\label{prop:F0-frob}
Let $\rho_0=\rho_{F_0}$. Then
\[
       \rho_0(\Frob_K)=1.
\]
Consequently $K(F_0[p^\infty])/K$ is totally ramified.
\end{proposition}

\begin{proof}
Equation~\eqref{eq:pseries-modp} gives
\[
    [p]_{\overline F_0}^{\circ2}(X,Y)=(X^q,Y^q).
\]
Thus the $q$-power Frobenius of the special fibre is $[p^2]$. In the arithmetic Artin and covariant Tate-module conventions, the CM Frobenius formula is
\begin{equation}\label{eq:CM-Frob-formula}
     \Fr_{\overline F/\Fq}=\rho_F(\Frob_K)\,R_\Phi(p).
\end{equation}
This is the formula displayed in the proof of \cite[Proposition~3.7.11]{CCO} before (3.7.11.1), with $E'=E=K$ and $\pi_{E'}=p$; for its general form, \cite{CCO} refers to [26, B.4, B.5] of its bibliography. Since $R_\Phi(p)=p^2$, comparison gives the result.
\end{proof}

\subsection{Descent}\label{sec:descent}

Consider pairs $(F,\iota)$, where $F$ is a formal group over $\Zp$ and $\iota$ an integral $\cO$-action on $F$ of the fixed labelled type $\Phi$, defined over $\cO$ and satisfying \eqref{eq:automatic-descent}; an isomorphism of pairs is an isomorphism over $\Zp$ commuting with the actions. By Corollary~\ref{cor:CM-descends}, every $F/\Zp$ with integral CM of type $\Phi$ carries such an $\iota$, after relabelling. By Theorem~\ref{thm:CCO-geometric}, there is an $\cO$-linear isomorphism $\theta\colon F_0\to F$ over $\cO_{\Qcur}$. The $\cO$-linear endomorphisms of $F_0$ over $\cO_{\Qcur}$ are the $\iota_0(a)$, $a\in\cO$: such an endomorphism acts on the free $\cO$-module $T_pF_0$ of rank one through an element of $\cO$, and an endomorphism is determined by its action on $T_pF_0$ \cite[\S3.7.1]{CCO}.

\begin{lemma}\label{lem:semilinear}
One has $\theta^{-1}\circ\varphi(\theta)=\iota_0(c)$ for a unique $c\in\cO^\times$. Replacing $\theta$ by $\theta\circ\iota_0(b)$, $b\in\cO^\times$, replaces $c$ by
\[
       c'=b^{-1}c\sigma(b).
\]
\end{lemma}

\begin{proof}
As $F_0$ and $F$ are defined over $\Zp$, $\varphi(\theta)$ is an isomorphism of $F_0$ onto $F$; by \eqref{eq:automatic-descent} for $\iota_0$ and for $\iota$, it is $\cO$-linear. Hence $\theta^{-1}\circ\varphi(\theta)$ is an $\cO$-linear automorphism of $F_0$. The second assertion follows from $\varphi(\iota_0(b))=\iota_0(\sigma(b))$.
\end{proof}

Put
\begin{equation}\label{eq:epsilon-norm}
      \varepsilon=N_{K/\Qp}(c)
      =c\sigma(c)\cdots\sigma^{h-1}(c)\in\Zp^\times.
\end{equation}

\begin{proposition}\label{prop:descent-classes}
The class of $c$ modulo $c\sim b^{-1}c\sigma(b)$ depends only on, and determines, the isomorphism class of $(F,\iota)$. The norm induces a bijection of the set of these classes onto $\Zp^\times$.
\end{proposition}

\begin{proof}
An isomorphism $g\colon(F,\iota)\to(F',\iota')$ satisfies $\varphi(g)=g$; with $\theta'=g\circ\theta$ one has $\theta'^{-1}\circ\varphi(\theta')=\theta^{-1}\circ\varphi(\theta)$. Conversely, let $(F',\iota')$ give the same class. By Lemma~\ref{lem:semilinear}, $\theta'$ may be chosen with $\theta'^{-1}\circ\varphi(\theta')=\theta^{-1}\circ\varphi(\theta)$; then $f=\theta'\circ\theta^{-1}$ is $\cO$-linear and $\varphi(f)=f$. The automorphism $\sigma$ of $\cO_{\Qcur}$ induces $x\mapsto x^p$ on the residue field $\overline{\mathbf F}_p$, whose fixed field is $\Fp$; by successive approximation, the fixed ring of $\sigma$ in $\cO_{\Qcur}$ is $\Zp$. Hence $f$ is an isomorphism of $(F,\iota)$ onto $(F',\iota')$.

The norm is unchanged by $c\mapsto b^{-1}c\sigma(b)$. Conversely, if $c$ and $c'$ have the same norm, integral Hilbert 90 gives
\[
      c'/c=b^{-1}\sigma(b)
\]
for some $b\in\cO^\times$ \cite[Chapter~X, Proposition~2]{SerreLF} and \cite[Proposition~2.1]{MilneCFT}; a solution $b\in K^\times$ may be multiplied by a power of $p$, which is a uniformizer of $K$. The norm $\cO^\times\to\Zp^\times$ is surjective because $K/\Qp$ is unramified.
\end{proof}

\begin{lemma}\label{lem:rho-frob-eps}
With $F$ and $\varepsilon$ as above,
\begin{equation}\label{eq:rho-frob-eps}
        \rho_F(\Frob_K)=\varepsilon.
\end{equation}
\end{lemma}

\begin{proof}
By induction, $\varphi^k(\theta)=\theta\circ\iota_0\bigl(c\sigma(c)\cdots\sigma^{k-1}(c)\bigr)$; in particular $\theta^{-1}\circ\varphi^h(\theta)=\iota_0(\varepsilon)$. Let bars denote reduction modulo the maximal ideal of $\cO_{\Qcur}$. For a power series $g$ over a ring of characteristic $p$ one has $g(\mathbf X)^q=g^{(q)}(\mathbf X^q)$, where $g^{(q)}$ is obtained by raising the coefficients to the power $q$. As $\sigma^h$ induces $x\mapsto x^q$ on $\overline{\mathbf F}_p$, it follows that
\[
   \overline\theta^{\,-1}\circ\Fr_{\overline F/\Fq}\circ\overline\theta
     =\overline{\iota_0(\varepsilon)}\circ\Fr_{\overline F_0/\Fq}.
\]
Since $\overline\theta$ is $\cO$-linear, \eqref{eq:CM-Frob-formula} for $F$ and for $F_0$ gives
\[
   \overline{\iota_0\bigl(\rho_F(\Frob_K)R_\Phi(p)\bigr)}
     =\overline{\iota_0\bigl(\varepsilon\,\rho_0(\Frob_K)R_\Phi(p)\bigr)}.
\]
Reduction is faithful \cite[Proposition~1.4.4.3]{CCO}, and $\iota_0$ is injective. Hence
\[
   \rho_F(\Frob_K)=\varepsilon\,\rho_0(\Frob_K),
\]
and Proposition~\ref{prop:F0-frob} gives \eqref{eq:rho-frob-eps}.
\end{proof}

\subsection{Sparse representatives and classification}\label{sec:sparse}

Fix $1\le r<h/2$, put $h_2=r$, $h_1=h-r$, and let $\varepsilon\in\Zp^\times$. Set $\delta=\varepsilon^{-1}$. Consider
\begin{equation}\label{eq:twisted-rec}
  \Lambda_{1}=X+\frac{\delta}{p}\Lambda_{2}^{[h_1]},
  \qquad
  \Lambda_{2}=Y+\frac1p\Lambda_{1}^{[h_2]}.
\end{equation}
Its normalized solution is
\begin{align}
\Lambda_{1}(X,Y)
 &=X+\sum_{k\ge1}\frac{\varepsilon^{-k}}{p^{2k}}X^{p^{kh}}
   +\sum_{k\ge0}\frac{\varepsilon^{-(k+1)}}{p^{2k+1}}Y^{p^{h_1+kh}},\label{eq:sparse1}\\
\Lambda_{2}(X,Y)
 &=Y+\sum_{k\ge1}\frac{\varepsilon^{-k}}{p^{2k}}Y^{p^{kh}}
   +\sum_{k\ge0}\frac{\varepsilon^{-k}}{p^{2k+1}}X^{p^{h_2+kh}}.\label{eq:sparse2}
\end{align}
Let
\[
      F_{r,\varepsilon}(\mathbf X,\mathbf Y)
       =\Lambda^{-1}\bigl(\Lambda(\mathbf X)+\Lambda(\mathbf Y)\bigr).
\]

\begin{theorem}\label{thm:sparse}
The formal group $F_{r,\varepsilon}$ is defined over $\Zp$. It has height $h$, vector height $\{r,h-r\}$, and integral CM of type $\{\id,\sigma^r\}$. Moreover,
\[
      \rho_{r,\varepsilon}(\Frob_K)=\varepsilon.
\]
\end{theorem}

\begin{proof}
Apply the functional-equation lemma \cite[Lemma~2.3]{HazFEL} with $B=\Zp$, $L=\Qp$, ideal $p\Zp$, coefficient endomorphism the identity, and the parameter $q$ of that lemma equal to $p$. The only nonzero coefficient matrices are
\[
 s_{h_1}=\frac1p\begin{pmatrix}0&\delta\\0&0\end{pmatrix},
 \qquad
 s_{h_2}=\frac1p\begin{pmatrix}0&0\\1&0\end{pmatrix}.
\]
They satisfy $ps_i\in M_2(\Zp)$, and \eqref{eq:twisted-rec} gives
\[
 \Lambda-\sum_{i\ge1}s_i\Lambda^{[i]}
     =\begin{pmatrix}X\\Y\end{pmatrix}.
\]
Since the linear coefficient of $\Lambda$ is $I_2$, all the hypotheses of the lemma are satisfied, and its assertion (2.5) gives $F_{r,\varepsilon}/\Zp$. This is the argument of \cite[Lemma~3.2]{AS} with the unit $\delta$ included; no coprimality assumption is used.

The first nonzero $p$-power terms of the reduced $p$-series are $\overline\delta Y^{p^{h_1}}$ and $X^{p^{h_2}}$, by the same comparison as in \cite[Proposition~3.6]{AS}; in particular, its first nonzero homogeneous degree is $p^{h_2}$. Iterating the Frobenius factorization criterion cited after Definition~\ref{def:vector-height} shows that a homomorphism with maximal Frobenius exponent $a$ has first nonzero homogeneous degree $p^a$. Hence $a=h_2=r$, and the vector height is $\{r,h-r\}$. From \eqref{eq:twisted-rec},
\begin{align*}
 \delta^{-1}p^2\Lambda_1-\Lambda_1^{[h]}
     &=\delta^{-1}p^2X+pY^{p^{h_1}},\\
 \delta^{-1}p^2\Lambda_2-\Lambda_2^{[h]}
     &=\delta^{-1}p^2Y+\delta^{-1}pX^{p^{h_2}}.
\end{align*}
The functional-equation lemma gives
\begin{equation}\label{eq:q-frob-eps}
      [\delta^{-1}p^2]_{\overline F_{r,\varepsilon}}(X,Y)=(X^q,Y^q).
\end{equation}
Hence the height is $h$.

For $a\in\mu_{q-1}$,
\[
 \Lambda(aX,\sigma^r(a)Y)
   =\begin{pmatrix}a&0\\0&\sigma^r(a)\end{pmatrix}\Lambda(X,Y).
\]
Together with the scalar $\Zp$-action this gives the integral $\cO$-action and the stated type. Finally \eqref{eq:q-frob-eps} and \eqref{eq:CM-Frob-formula} give the Frobenius value.
\end{proof}

\begin{theorem}\label{thm:fixed-type-classification}
For a fixed labelled non-split type $\Phi_r$, the map
\[
      [(F,\iota)]\longmapsto \rho_F(\Frob_K),
\]
on isomorphism classes of pairs as in Section~\ref{sec:descent}, is a bijection onto $\Zp^\times$. The class $\varepsilon$ is represented by $F_{r,\varepsilon}$.
\end{theorem}

\begin{proof}
By Proposition~\ref{prop:descent-classes} and Lemma~\ref{lem:rho-frob-eps}, the map is injective. By Theorem~\ref{thm:sparse}, $F_{r,\varepsilon}$ has image $\varepsilon$.
\end{proof}

\begin{theorem}\label{thm:underlying-classification}
Let \(F/\mathbf Z_p\) be a two-dimensional formal group of finite height \(h\) with integral CM by \(\mathcal O_K\) of non-split type, where \(K/\mathbf Q_p\) is the unramified extension of degree \(h\). Then there are unique
\[
      1\le r<h/2,\qquad \varepsilon\in\Zp^\times,
\]
such that
\[
      F\simeq_{\Zp}F_{r,\varepsilon}.
\]
\end{theorem}

\begin{proof}
Relabel the CM action so that its type contains $\id$, and exchange the two tangent characters if necessary. This gives a unique $r$ with $1\le r<h/2$. Corollary~\ref{cor:CM-descends} and Theorem~\ref{thm:fixed-type-classification} give the required representative.

If $F_{r,\varepsilon}\simeq F_{s,\eta}$ over $\Zp$, the isomorphism conjugates their geometric endomorphism rings. Theorem~\ref{thm:rigidity} therefore identifies the Galois orbits of the two CM types, so $r=s$. The induced automorphism of $K$ fixes the scalars $\Zp^\times$, hence $\varepsilon=\eta$.
\end{proof}

\begin{remark}\label{rem:teichmuller}
The isomorphism classes corresponding to \(\varepsilon\in\mu_{p-1}\) are realized by linear twists of \(F_0\). Let $c\in\mu_{q-1}$, and choose Teichm\"uller units $a,b\in\cO_{\Qcur}^\times$ with
\[
      \varphi(a)=c^{-1}a,
      \qquad
      \varphi(b)=\sigma^{h_2}(c)^{-1}b.
\]
Put $A=\operatorname{diag}(a,b)$ and $g_c(X,Y)=(aX,bY)$; by \eqref{eq:teich-action}, $\varphi(g_c)=[c]_{F_0}^{-1}\circ g_c$. The law $F_c=g_c^{-1}F_0(g_c(\mathbf X),g_c(\mathbf Y))$ is integral over $\cO_{\Qcur}$ and fixed by $\varphi$, hence defined over $\Zp$ (proof of Proposition~\ref{prop:descent-classes}); its logarithm is $\Lambda_c(X,Y)=A^{-1}L_0(aX,bY)$. As $g_c$ commutes with the $[\zeta]_{F_0}$, $\zeta\in\mu_{q-1}$, these are endomorphisms of $F_c$ satisfying \eqref{eq:automatic-descent}, and $\theta=g_c^{-1}$ is an $\cO$-linear isomorphism of $F_0$ onto $F_c$ with $\theta^{-1}\circ\varphi(\theta)=[c]_{F_0}$. By Lemma~\ref{lem:rho-frob-eps} and Theorem~\ref{thm:fixed-type-classification},
\[
       F_c\simeq_{\Zp}F_{r,\varepsilon},\qquad \varepsilon=N_{K/\Qp}(c)\in\mu_{p-1}.
\]
As the norm $\mu_{q-1}\to\mu_{p-1}$ is surjective, every $\varepsilon\in\mu_{p-1}$ occurs.
\end{remark}

\begin{remark}\label{rem:matson}
Let $u\in\Zp^\times$, $\pi=pu$, $\Psi=(Y^{p^{h_1}},X^{p^{h_2}})$, and let $\lambda$ be the normalized solution of
\[
   \lambda_1=X+\pi^{-1}\lambda_2^{[h_1]},\qquad
   \lambda_2=Y+\pi^{-1}\lambda_1^{[h_2]};
\]
put $F_{\pi,\Psi}(\mathbf X,\mathbf Y)=\lambda^{-1}\bigl(\lambda(\mathbf X)+\lambda(\mathbf Y)\bigr)$. The proof of Theorem~\ref{thm:sparse} applies with both coefficients equal to $\pi^{-1}$: $F_{\pi,\Psi}$ is defined over $\Zp$, has vector height $\{r,h-r\}$ and integral CM of type $\{\id,\sigma^r\}$, and $[\pi^2]$ reduces to $(X^q,Y^q)$. By \eqref{eq:CM-Frob-formula} and the faithfulness of reduction \cite[Proposition~1.4.4.3]{CCO}, $\rho_F(\Frob_K)=u^2$ for $F=F_{\pi,\Psi}$, and Theorem~\ref{thm:fixed-type-classification} gives
\[
   F_{pu,\Psi}\simeq_{\Zp}F_{r,u^2}.
\]
For $u=1$, $\lambda=L_0$ and $F_{p,\Psi}=F_0=F_{r,1}$. By Theorem~\ref{thm:underlying-classification}, \(F_{pu,\Psi}\simeq_{\mathbf Z_p}F_{pu',\Psi}\) if and only if \(u'=\pm u\). All are isomorphic over \(\mathcal O_{\widehat{\mathbf Q_p^{\mathrm{ur}}}}\) (Theorem~\ref{thm:CCO-geometric}), and two are isomorphic over the ring of integers of a finite extension of \(\mathbf Q_p\) if and only if \(v=u'/u\in\mu_{p-1}\). Necessity follows from their Tate characters, whose quotient is unramified with value \(v^2\) at \(\mathrm{Frob}_K\). Conversely, for \(v\in\mu_{p-1}\), choose a root of unity \(a\) with \(a^{q-1}=v^2\) and put \(b=v^{-1}a^{p^{h_2}}\). Comparison of the logarithms shows that
\[
(X,Y)\longmapsto(aX,bY)
\]
is an isomorphism \(F_{pu,\Psi}\to F_{pu',\Psi}\), defined over a finite unramified extension.

In the notation of \cite{Matson}, the group $F_{\iota(\pi),\Phi}$ of \cite[Theorem~3.2.5]{Matson}, with $E=\Qp$ and $\Phi=\Psi$, has the logarithm defined by $(I-\iota(\pi)^{-1}S)\lambda=X$ \cite[proof of Theorem~3.2.5]{Matson}; as $\iota(\pi)=\pi I_2$, these are the functional equations above, and $F_{\iota(\pi),\Phi}=F_{\pi,\Psi}$. Thus the groups obtained from her construction with $\pi=pu$, $u\in\Zp^\times$, represent exactly the classes $\varepsilon\in(\Zp^\times)^2$, and \cite[Theorem~3.2.5(2)]{Matson} holds over $\cO_{\Qcur}$. This comparison concerns uniformizers in the base field; her theorem also permits uniformizers in the larger CM field. For odd $h$, the remaining classes are those whose torsion tower contains the unramified quadratic extension of $K$ (Corollary~\ref{cor:unramified-part}).
\end{remark}

\begin{remark}\label{rem:general-descent}
In the setting of Remark~\ref{rem:general-rigidity}, let $\Phi$ be the type of a group $F_{\pi,\Psi}$ of \cite{Matson} whose graph is a cycle. Section~\ref{sec:descent} applies with $\Zp$, $\Qcur$ and $N_{K/\Qp}$ replaced by $\cO_E$, the completion of $E^{\mathrm{ur}}$ and $N_{L/E}$: the isomorphism classes over $\cO_E$ of pairs $(F,\iota)$ of type $\Phi$ correspond bijectively to $\cO_E^\times$, every class being realized by completed unramified descent \cite[Corollary~1.4.5.2]{CCO}. By the argument of Remark~\ref{rem:matson}, the class of $F_{\pi u,\Psi}$, $u\in\cO_E^\times$, is $u^g$; thus her construction, restricted to uniformizers $\pi u$ in the base field, represents the classes in $(\cO_E^\times)^g$. Representatives of the other classes, by functional equations analogous to \eqref{eq:twisted-rec}, are not treated here.
\end{remark}

\section{Torsion fields}\label{sec:torsion}

This section determines the torsion fields of the groups $F_{r,\varepsilon}$ as explicit local class fields. Their Galois groups are governed by the reflex image $H$ and its reductions modulo $p^n$.

The decomposition $\cO^\times=\mu_{q-1}\times(1+p\cO)$ gives
\begin{equation}\label{eq:H-decomp}
 H=\mu_{q-1}^{\,1+p^{h_1}}\times
    \exp_p\bigl(p(1+\tau)\cO\bigr),
\end{equation}
where $\exp_p$ denotes the $p$-adic exponential.

\begin{proposition}\label{prop:H-structure}
Let $d=\gcd(h_1,h_2)$ and $m=h/d$, and let $C_k$ denote a cyclic group of order $k$. Then
\[
H\simeq
\begin{cases}
 C_{(q-1)/2}\times\Zp^h,
 &m\text{ odd},\\[4pt]
 C_{(q-1)/(p^d+1)}\times\Zp^{h-d},
 &m\text{ even}.
\end{cases}
\]
For $n\ge1$, let $H_n$ denote the image of $H$ in
$(\cO/p^n\cO)^\times$. Then
\[
H_n\simeq
\begin{cases}
 C_{(q-1)/2}\times C_{p^{n-1}}^{\,h},
 &m\text{ odd},\\[4pt]
 C_{(q-1)/(p^d+1)}\times C_{p^{n-1}}^{\,h-d},
 &m\text{ even}.
\end{cases}
\]
\end{proposition}

\begin{proof}
On $\mu_{q-1}$ the reflex norm is $z\mapsto z^{1+p^{h_1}}$. Write $h=dm$ and $h_1=da$ with $\gcd(a,m)=1$, and put $x=p^d$. Then
\[
   \gcd(x^m-1,x^a+1)=
   \begin{cases}
      2,&m\text{ odd},\\
      x+1,&m\text{ even}.
   \end{cases}
\]
This gives the tame factor.

Put $W=(1+\tau)\cO$. By Lemma~\ref{lem:one-plus-tau}, $W=\cO$ if $m$ is odd; if $m$ is even, $W$ is free of rank $h-d$, and $W\cap p^s\cO=p^sW$ for $s\ge0$.

In both cases, logarithm identifies the image of
$\exp_p(pW)$ modulo $p^n$ with
\[
   \frac{pW}{pW\cap p^n\cO}
   =\frac{pW}{p^nW}
   \simeq W/p^{n-1}W.
\]
Together with the tame factor computed above, this gives
the asserted descriptions of $H$ and $H_n$.
\end{proof}

Write $F_{r,\varepsilon}=F_\varepsilon$ and $\rho_{r,\varepsilon}=\rho_\varepsilon$, and put
\[
      L_{\varepsilon,n}=K(F_\varepsilon[p^n]),
      \qquad L_{\varepsilon,\infty}=\bigcup_{n\ge1}L_{\varepsilon,n}.
\]

\begin{theorem}\label{thm:torsion-recip}
For $a\in\mathbf Z$ and $u\in\cO^\times$,
\begin{equation}\label{eq:torsion-recip}
      \rho_\varepsilon(r_K(p^a u))
        =\varepsilon^aR_\Phi(u)^{-1}.
\end{equation}
The field $L_{\varepsilon,n}$ is the local class field of
\begin{equation}\label{eq:norm-subgroup}
  N_{\varepsilon,n}
   =\bigl\{p^a u:\varepsilon^aR_\Phi(u)^{-1}
        \in1+p^n\cO\bigr\}.
\end{equation}
\end{theorem}

\begin{proof}
On units, \eqref{eq:torsion-recip} is Theorem~\ref{thm:CM-inertia}; on $p$ it is Theorem~\ref{thm:sparse}. The norm subgroup is the inverse image of the kernel of the character modulo $p^n$. Local class field theory gives the result \cite[Chapter~XIV, Theorem~1]{SerreLF}.
\end{proof}

Every scalar principal unit belongs to $H$. Indeed, if $v\in1+p\Zp$, then
\[
   \log(v)=(1+\tau)\frac{\log(v)}2.
\]

\begin{lemma}\label{lem:scalar-quotient}
The image of $\Zp^\times$ in $\cO^\times/H$ is trivial when $h$ is even. When $h$ is odd, it has order two, and the class of $\varepsilon$ is trivial exactly when $\bar\varepsilon\in\Fp^\times$ is a square.
\end{lemma}

\begin{proof}
Only the Teichm\"uller factor remains. Let $g$ generate $\mu_{q-1}$ and put
\[
      S=(q-1)/(p-1)=1+p+\cdots+p^{h-1}.
\]
If $h$ is odd, then $m$ is odd and $H\cap\mu_{q-1}$ is the subgroup of squares. Since $S$ is odd, the quotient on scalars is the quadratic character of $\Fp^\times$. If $h$ is even and $m$ is odd, then $S$ is even. If $m$ is even, $p^d+1$ divides $S$. In both cases every scalar Teichm\"uller unit belongs to the tame image.
\end{proof}

\begin{corollary}\label{cor:Galois-groups}
For $n\ge1$,
\[
\Gal(L_{\varepsilon,n}/K)\simeq
\begin{cases}
 C_{(q-1)/2}\times C_{p^{n-1}}^{\,h},
   &m\text{ odd and }(h\text{ even or }\bar\varepsilon\text{ a square}),\\
 C_{q-1}\times C_{p^{n-1}}^{\,h},
   &h\text{ odd and }\bar\varepsilon\text{ a nonsquare},\\
 C_{(q-1)/(p^d+1)}\times C_{p^{n-1}}^{\,h-d},
   &m\text{ even}.
\end{cases}
\]
\end{corollary}

\begin{proof}
Combine Proposition~\ref{prop:H-structure} with Lemma~\ref{lem:scalar-quotient}.
\end{proof}

\begin{corollary}\label{cor:unramified-part}
If $h$ is even, every $L_{\varepsilon,\infty}/K$ is totally ramified. If $h$ is odd, its maximal unramified subextension is trivial when $\bar\varepsilon$ is a square and quadratic when $\bar\varepsilon$ is a nonsquare.
\end{corollary}

\begin{proof}
By Theorem~\ref{thm:torsion-recip}, the maximal unramified subextension of $L_{\varepsilon,\infty}/K$ has degree the order of the class of $\varepsilon$ in $\cO^\times/H$. Lemma~\ref{lem:scalar-quotient} gives the result.
\end{proof}

\begin{example}
For $\varepsilon=1$, Theorem~\ref{thm:torsion-recip} gives
\[
      \rho_0(r_K(p^a u))=R_\Phi(u)^{-1}.
\]
Hence every finite torsion layer of $F_0$ is totally ramified. If $m$ is odd,
\[
      [K(F_0[p^n]):K]=\frac{q-1}{2}p^{h(n-1)}.
\]
For $n=1$, $h$ odd, and $h_1,h_2>1$ coprime, this recovers \cite[Theorem~5.6]{AS}.
\end{example}

\begin{example}
Take $p=3$ and $(h_1,h_2)=(2,1)$. Then $h=3$, $q=27$, and
\[
      H\simeq C_{13}\times\mathbf Z_3^3.
\]
For $\varepsilon=1$,
\[
      [K(F_0[3^n]):K]=13\cdot3^{3(n-1)}.
\]
If $\bar\varepsilon=2$, the torsion tower contains the unramified quadratic extension of $K$ and
\[
      [K(F_\varepsilon[3^n]):K]=26\cdot3^{3(n-1)}.
\]
\end{example}

\begin{example}
Take $p=3$ and $(h_1,h_2)=(3,1)$. Then $h=4$, $q=81$, and
\[
      H\simeq C_{20}\times\mathbf Z_3^3.
\]
Every $\mathbf Z_3$-form has totally ramified torsion tower over $K=\mathbf Q_{3^4}$, and
\[
      [K(F_\varepsilon[3^n]):K]=20\cdot3^{3(n-1)}.
\]
\end{example}

\section{The equal-height case}\label{sec:equal-height}

This section treats the remaining type $\{\id,\sigma^d\}$, $h=2d$. The canonical group splits integrally, and the $\Zp$-forms are classified by matrices up to semilinear conjugation. The matrix of Frobenius on the Tate module then determines which forms have complex multiplication, their geometric endomorphism algebras and their torsion fields.

Assume $h=2d$ and put
\[
      K_0=\mathbf Q_{p^d},\qquad \cO_0=\mathbf Z_{p^d},
      \qquad K=\mathbf Q_{p^{2d}}.
\]
The type $\{\id,\sigma^d\}$ has stabilizer $\{1,\sigma^d\}$ and reflex field $K_0$. Theorem~\ref{thm:rigidity} fails for this type: by \eqref{eq:split-end} below, the geometric endomorphism algebra of $F^{\mathrm{sp}}$ is $M_2(K_0)$. For $d$ odd its conclusion holds for other forms (Corollary~\ref{cor:split-CM}).

Let $F^{\mathrm{sp}}$ be the equal-height Abdellatif--Sarkar group and set
\[
       J(X,Y)=(Y,X).
\]

\begin{proposition}\label{prop:split}
The endomorphisms
\[
      e_+=\frac{1+J}{2},\qquad e_-=\frac{1-J}{2}
\]
are orthogonal idempotents. They give
\[
       F^{\mathrm{sp}}\simeq_{\Zp}F_+\times F_-,
\]
where $F_\pm$ are one-dimensional of height $d$ with integral CM by $\cO_0$. Moreover,
\[
      [p]_{\overline F_+}(T)=T^{p^d},
      \qquad
      [p]_{\overline F_-}(T)=-T^{p^d}.
\]
\end{proposition}

\begin{proof}
The symmetry $L_0\circ J=J\circ L_0$ shows that $J$ is an
automorphism of $F^{\mathrm{sp}}$. Since $p$ is odd, the
endomorphisms $e_\pm=(1\pm J)/2$ are integral and satisfy
\[
   e_\pm^2=e_\pm,\qquad
   e_+e_-=e_-e_+=0,\qquad
   e_++e_-=1.
\]
Here addition is taken in the endomorphism ring, using the
formal group law, and multiplication is composition.

The logarithm $L_0$ is odd, so
\[
   [-1]_{F^{\mathrm{sp}}}(X,Y)=(-X,-Y).
\]
Consequently, the images of $e_+$ and $e_-$ are the diagonal
$Y=X$ and the antidiagonal $Y=-X$, respectively. The induced
one-dimensional formal group laws $F_+$ and $F_-$ are
characterized by
\[
   F^{\mathrm{sp}}\bigl((S,\pm S),(T,\pm T)\bigr)
   =
   \bigl(F_\pm(S,T),\pm F_\pm(S,T)\bigr).
\]
The homomorphism
\[
   \psi\colon F_+\times F_-\longrightarrow F^{\mathrm{sp}},
   \qquad
   \psi(S,T)=
   F^{\mathrm{sp}}\bigl((S,S),(T,-T)\bigr),
\]
is an isomorphism: its inverse sends $\mathbf X$ to the first
coordinates of $e_+(\mathbf X)$ and $e_-(\mathbf X)$.
This follows from the idempotent relations and
\[
   \mathbf X
   =
   e_+(\mathbf X)+_{F^{\mathrm{sp}}}e_-(\mathbf X).
\]

Restricting the reduced $p$-series
\[
   [p]_{\overline F^{\mathrm{sp}}}(X,Y)
   =
   (Y^{p^d},X^{p^d})
\]
to these subgroups gives
\[
   [p]_{\overline F_+}(T)=T^{p^d},
   \qquad
   [p]_{\overline F_-}(T)=-T^{p^d}.
\]
Thus both factors have height $d$. The action of
$\cO_0=\cO^{\sigma^d}$ commutes with $J$ and therefore
preserves both factors. Its action on each tangent line is
scalar, giving an integral $\cO_0$-CM structure on each factor.
\end{proof}

The coordinate $T=X$ is used on $F_+$ and $F_-$, identified
with the diagonal $Y=X$ and the antidiagonal $Y=-X$,
respectively. Their normalized logarithms are
\[
   \ell_\pm(T)=L_{0,1}(T,\pm T).
\]
Indeed,
\[
   L_0(T,\pm T)=\bigl(\ell_\pm(T),\pm\ell_\pm(T)\bigr),
\]
and restriction of the logarithm identity for $L_0$ gives
\[
   \ell_\pm(F_\pm(S,T))
   =
   \ell_\pm(S)+\ell_\pm(T).
\]
Restricting the functional equations~\eqref{eq:AS-rec} yields
\[
   \ell_\pm(T)=T\pm\frac1p\ell_\pm(T^{p^d}),
\]
and iteration gives
\[
   \ell_+(T)=\sum_{j\ge0}\frac{T^{p^{dj}}}{p^j},
   \qquad
   \ell_-(T)=\sum_{j\ge0}(-1)^j\frac{T^{p^{dj}}}{p^j}.
\]

Let $\eta\in\bQp$ satisfy $\eta^{p^d-1}=-1$.
Then $\eta\in\cO^\times$, since $2(p^d-1)$ divides
$p^{2d}-1$. As
\[
   \eta^{p^{dj}}=(-1)^j\eta,
\]
one obtains
\[
   \ell_-(\eta T)=\eta\,\ell_+(T).
\]
Thus $T\mapsto\eta T$ is an isomorphism
$F_+\xrightarrow{\sim}F_-$ over $\cO$, and hence
\[
   F^{\mathrm{sp}}
   \simeq_{\cO}
   F_+\times F_+.
\]

Put $f_+=[p]_{F_+}$ and $f_-=[-p]_{F_-}$.
Since $\ell_-$ is odd, $[-1]_{F_-}(T)=-T$, and
Proposition~\ref{prop:split} gives
\[
   f_\pm(T)\equiv(\pm p)T\pmod{T^2},
   \qquad
   f_\pm(T)\equiv T^{p^d}\pmod p.
\]
The Lubin--Tate construction and uniqueness theorem
\cite[\S1, Lemma~1 and Theorem~1]{LT}
identify $F_+$ and $F_-$, after base change to $\cO_0$,
as Lubin--Tate formal $\cO_0$-modules attached to $p$
and $-p$, respectively.

For either sign, one has
\[
   \Gal\bigl(\Qp(F_\pm[p^\infty])/\Qp\bigr)
   \simeq
   \cO_0^\times\rtimes\Gal(K_0/\Qp),
\]
where $\Gal(K_0/\Qp)$ acts naturally on $\cO_0^\times$.

Indeed, $T_pF_\pm$ is free of rank one over $\cO_0$.
For $\gamma\in G_{\Qp}$ and $a\in\cO_0$, one has
\[
   \gamma([a]_{F_\pm})=[\gamma(a)]_{F_\pm},
\]
where $\gamma$ acts coefficientwise on the left.
This follows from
\[
   [a]_{F_\pm}(T)
   =\ell_\pm^{-1}\bigl(a\,\ell_\pm(T)\bigr),
\]
since $\ell_\pm$ has coefficients in $\Qp$.
Consequently, the action on the Tate module is semilinear:
\[
   \gamma(av)=\gamma(a)\,\gamma(v),
   \qquad a\in\cO_0,\quad v\in T_pF_\pm.
\]
In particular, an element acting trivially on $T_pF_\pm$
fixes $K_0$, so
\[
   K_0\subseteq\Qp(F_\pm[p^\infty]).
\]

Choosing an $\cO_0$-basis of $T_pF_\pm$ gives a homomorphism
\[
   \widetilde\rho_\pm\colon G_{\Qp}
   \longrightarrow
   \cO_0^\times\rtimes\Gal(K_0/\Qp),
\]
whose projection to the second factor is restriction to $K_0$.
Its restriction to $G_{K_0}$ has image $\cO_0^\times$
by Lubin--Tate theory \cite[Theorem~2]{LT}.
Since its projection to $\Gal(K_0/\Qp)$ is also surjective,
its image is the entire semidirect product.
Its kernel consists precisely of the elements fixing all
$p$-power torsion points of $F_\pm$, which proves the claim.

Let $\mathcal R$ be $\cO_L$, for a finite extension $L/K$, or
$\cO_{\Qcur}$. The formal logarithm shows that every endomorphism
of $F_+$ commutes with $\cO_0$. Since $T_pF_+$ is free of rank one
over $\cO_0$, faithfulness of the action on the Tate module
\cite[\S3.7.1]{CCO} gives
$\End_{\mathcal R}(F_+)=\cO_0$. As
$F^{\mathrm{sp}}\simeq_{\mathcal R}F_+\times F_+$, one obtains
\begin{equation}\label{eq:split-end}
      \End_{\mathcal R}(F^{\mathrm{sp}})\simeq M_2(\cO_0),
      \qquad
      \End^0_{\mathcal R}(F^{\mathrm{sp}})\simeq M_2(K_0).
\end{equation}
These identifications also hold for the geometric endomorphism rings.

Let $G/\Zp$ be a two-dimensional formal group with integral CM
of type $\{\id,\sigma^d\}$, with the action defined over $\cO_L$
for some finite extension $L/K$.
The extension $L\Qcur/\Qcur$ is finite and totally ramified.
By Theorem~\ref{thm:CCO-geometric},
$G\simeq F^{\mathrm{sp}}$ over $\cO_{L\Qcur}$.
Since both groups are defined over $\cO_{\Qcur}$, this isomorphism
descends to $\cO_{\Qcur}$ by \cite[Lemma~3.7.6]{CCO}.
Hence, by \eqref{eq:split-end},
\[
      \End_{\cO_{\Qcur}}(G)\simeq M_2(\cO_0).
\]

\begin{proposition}\label{prop:split-descents}
The formal groups over $\Zp$ which become isomorphic to
$F_+\times F_+$ over $\cO_{\Qcur}$ are classified, up to
isomorphism over $\Zp$, by matrices $C\in\mathrm{GL}_2(\cO_0)$
modulo
\[
      C\sim B^{-1}C\sigma_0(B),
      \qquad B\in\mathrm{GL}_2(\cO_0),
\]
where $\sigma_0$ is the arithmetic Frobenius of $K_0/\Qp$.
The classes of $F_+\times F_+$ and $F^{\mathrm{sp}}$ are
represented by $I_2$ and $\operatorname{diag}(1,u)$, respectively,
where, with $\eta$ as above,
\[
      u=\eta^{p-1}\in\cO_0^\times,
      \qquad N_{K_0/\Qp}(u)=-1.
\]
\end{proposition}

\begin{proof}
By \eqref{eq:split-end},
\[
      \Aut_{\cO_{\Qcur}}(F_+\times F_+)
      =\mathrm{GL}_2(\cO_0).
\]
For $a\in\cO_0$, one has
$[a]_{F_+}=\ell_+^{-1}\circ(a\ell_+)$.
Since $\ell_+$ has coefficients in $\Qp$,
\[
      \varphi([a]_{F_+})=[\sigma_0(a)]_{F_+}.
\]
Thus $\varphi$ acts on the automorphism group entrywise
through $\sigma_0$.

For a form $G$, choose an isomorphism
$\theta\colon F_+\times F_+\to G$ over $\cO_{\Qcur}$ and put
\[
      C=\theta^{-1}\circ\varphi(\theta).
\]
Since both groups are defined over $\Zp$, this is an element
of $\mathrm{GL}_2(\cO_0)$. Replacing $\theta$ by $\theta\circ B$
replaces $C$ by
\[
      (\theta\circ B)^{-1}\circ\varphi(\theta\circ B)
      =B^{-1}C\sigma_0(B).
\]
The resulting class depends only on the $\Zp$-isomorphism
class of $G$.

Suppose that two forms $G_1,G_2$ give the same class.
After changing one of the chosen isomorphisms, one may assume
that $\varphi(\theta_i)=\theta_i\circ C$ for the same matrix $C$.
Then $f=\theta_2\circ\theta_1^{-1}$ satisfies
\[
      \varphi(f)
      =(\theta_2\circ C)\circ(\theta_1\circ C)^{-1}
      =f.
\]
As $\cO_{\Qcur}^{\sigma=1}=\Zp$, both $f$ and its inverse
are defined over $\Zp$.

It remains to show that every matrix class occurs.
For $C\in\mathrm{GL}_2(\cO_0)$, the map
\[
      n\longmapsto(C,\sigma_0)^n
\]
from $\mathbf Z$ to the profinite group
$\mathrm{GL}_2(\cO_0)\rtimes\Gal(K_0/\Qp)$ extends continuously
to $\widehat{\mathbf Z}$: modulo $p^m$, its image is finite for every
$m\ge1$. 
Its first component is a continuous cocycle
\[
      z_C\colon\widehat{\mathbf Z}
      \longrightarrow\mathrm{GL}_2(\cO_0)
\]
for the action
\[
      t\cdot A=\sigma_0^t(A),
\]
where $\sigma_0$ acts entrywise and the exponent is taken
modulo $d$. For positive integers $n$, one has
\[
      z_C(n)=C\sigma_0(C)\cdots\sigma_0^{n-1}(C).
\]
Let $\rho$ be the Tate representation of $F_+\times F_+$.
For $g\in\Gal(\bQp/\Qp)$, let $\bar g\in\widehat{\mathbf Z}$ be its
image in the unramified quotient, with arithmetic Frobenius
corresponding to $1$. The formula
\[
      \rho_C(g)=z_C(\bar g)\rho(g)
\]
defines a continuous integral representation with the same
restriction to inertia as $\rho$.
By completed unramified descent
\cite[Corollary~1.4.5.2]{CCO},
it is the Tate representation of a $p$-divisible group over
$\Zp$ whose base change to $\cO_{\Qcur}$ is isomorphic to
$(F_+\times F_+)[p^\infty]$.
This group is connected, hence comes from a formal group $G$.
The isomorphism extending the given identification of generic
fibres has $\theta^{-1}\circ\varphi(\theta)=C$.
Thus every class occurs.

For $G=F_+\times F_+$, taking $\theta=\id$ gives $C=I_2$.
For $F^{\mathrm{sp}}$, use its $\Zp$-isomorphism with
$F_+\times F_-$ and take
\[
      \theta(S,T)=(S,\eta T).
\]
Since $\eta$ is a root of unity of order prime to $p$,
$\varphi(\eta)=\eta^p$, and therefore
\[
      C=\operatorname{diag}(1,\eta^{p-1}).
\]
The element $u=\eta^{p-1}$ satisfies $u^{p^d-1}=1$, so
$u\in\cO_0^\times$, and
\[
      N_{K_0/\Qp}(u)
      =u^{1+p+\cdots+p^{d-1}}
      =\eta^{p^d-1}
      =-1.
\]
\end{proof}

Thus the scalar parameter of the non-split case is replaced by matrix semilinear descent. By the above, every formal group over $\Zp$ with integral CM of type $\{\id,\sigma^d\}$ is among these forms.

Let $\chi_\pm\colon G_{K_0}\to\cO_0^\times$ be the Tate characters of $F_\pm$, and put $\Frob_{K_0}=r_{K_0}(p)$.

\begin{theorem}\label{thm:split-torsion}
For $a\in\mathbf Z$ and $u\in\cO_0^\times$,
\[
       \chi_+(r_{K_0}(p^a u))=u^{-1},
       \qquad
       \chi_-(r_{K_0}(p^a u))=(-1)^a u^{-1}.
\]
The torsion fields of $F_+$ and $F_-$ over $K_0$ are totally ramified. Their compositum has $K/K_0$ as maximal unramified subextension. Over $K$,
\[
   \Gal\bigl(K(F^{\mathrm{sp}}[p^n])/K\bigr)
       \simeq (\cO_0/p^n\cO_0)^\times.
\]
\end{theorem}
\begin{proof}
The groups $F_+$ and $F_-$ are Lubin--Tate formal
$\cO_0$-modules attached to $p$ and $-p$, respectively.
With the arithmetic normalization of $r_{K_0}$, Lubin--Tate theory
\cite{LT} gives
\[
      \chi_+(r_{K_0}(p))=1,\qquad
      \chi_-(r_{K_0}(-p))=1,\qquad
      \chi_\pm(r_{K_0}(u))=u^{-1}
      \quad(u\in\cO_0^\times).
\]
Since $p=(-p)(-1)$, one has $\chi_-(r_{K_0}(p))=-1$.
The character formulas follow. Lubin--Tate theory also shows
that the torsion fields of each factor over $K_0$ are
totally ramified.

Put $E_\pm=K_0(F_\pm[p^\infty])$ and
$\delta=\chi_-/\chi_+$. The character $\delta$ is trivial
on inertia and satisfies $\delta(\Frob_{K_0})=-1$.
It is therefore the unramified quadratic character
corresponding to $K/K_0$. Since
\[
      \ker\chi_+\cap\ker\chi_-
      =\ker\chi_+\cap\ker\delta,
\]
one obtains
\[
      E_+E_-=E_+K.
\]
As $E_+/K_0$ is totally ramified and $K/K_0$ is unramified,
$E_+K/K$ is totally ramified. Hence $K$ is the maximal
unramified subextension of the compositum over $K_0$.

Finally, the isomorphism
$F^{\mathrm{sp}}\simeq_{\cO}F_+\times F_+$ gives
\[
      K(F^{\mathrm{sp}}[p^n])=K(F_+[p^n]).
\]
The extensions $K/K_0$ and $K_0(F_+[p^n])/K_0$ are linearly
disjoint, being unramified and totally ramified, respectively.
Thus
\[
      \Gal\bigl(K(F^{\mathrm{sp}}[p^n])/K\bigr)
      \simeq
      \Gal\bigl(K_0(F_+[p^n])/K_0\bigr)
      \simeq(\cO_0/p^n\cO_0)^\times,
\]
where the last isomorphism is given by Lubin--Tate theory.
\end{proof}

The following proposition determines the geometric endomorphism rings of the forms
classified in Proposition~\ref{prop:split-descents} and
characterizes those with integral CM by $\cO$.

\begin{proposition}\label{prop:split-CM}
Let $G$ be a formal group over $\Zp$ which becomes isomorphic to $F_+\times F_+$ over $\cO_{\Qcur}$, and let $C$ represent its class. Put $N=z_C(d)=C\sigma_0(C)\cdots\sigma_0^{d-1}(C)$, and let $R$ be the commutant of $N$ in $M_2(\cO_0)$.
\begin{enumerate}
\item The centre $\cO_0$ of $\End_{\cO_{\Qcur}}(G)$ consists of endomorphisms defined over $\cO_0$. The module $T_pG$ is free of rank two over $\cO_0$; the group $G_{K_0}$ acts on it $\cO_0$-linearly, through an abelian quotient, and $\Frob_{K_0}$ acts by $N$ in a suitable basis.
\item If $N^k$ is scalar for some $k\ge1$, then $\End_{\cO_{\bQp}}(G)\simeq M_2(\cO_0)$, and every geometric endomorphism is defined over $\mathbf Z_{p^{kd}}$.
\item If no positive power of \(N\) is scalar, $\End_{\cO_{\bQp}}(G)=\End_{\cO_0}(G)\simeq R$.
\end{enumerate}
Hence $G$ has integral CM by $\cO$ if and only if some power of $N$ is scalar or $R\simeq\cO$. The type is then $\{\id,\sigma^d\}$, after relabelling.
\end{proposition}

\begin{proof}
Choose an isomorphism
$\theta\colon F_+\times F_+\to G$ over $\cO_{\Qcur}$ with
$\varphi(\theta)=\theta\circ C$. By \eqref{eq:split-end},
every endomorphism of $G$ over $\cO_{\Qcur}$ has the form
\[
      f_A=\theta A\theta^{-1},
      \qquad A\in M_2(\cO_0).
\]
Since $\varphi^d(\theta)=\theta N$ and $\varphi^d(A)=A$,
iteration gives
\[
      \varphi^{kd}(f_A)=f_{N^kAN^{-k}}.
\]
The fixed-ring argument in the proof of
Proposition~\ref{prop:descent-classes} gives
$\cO_{\Qcur}^{\sigma^{kd}=1}=\mathbf Z_{p^{kd}}$. Hence
\[
      \End_{\mathbf Z_{p^{kd}}}(G)
      =\{f_A:A\in R_k\},
\]
where $R_k$ is the commutant of $N^k$ in $M_2(\cO_0)$;
in particular, $R_1=R$.

The scalar matrices belong to $R$ and form the centre of
$M_2(\cO_0)$. They therefore give an $\cO_0$-action on $G$
defined over $\cO_0$. With this action, $\theta$ induces an
$\cO_0$-linear isomorphism
\[
      T_pG\simeq T_pF_+\oplus T_pF_+\simeq\cO_0^2.
\]
Since the action is defined over $\cO_0$, $G_{K_0}$ acts
$\cO_0$-linearly. Let
$\nu\colon G_{K_0}\to\widehat{\mathbf Z}$ be the unramified
quotient, with arithmetic Frobenius corresponding to $1$.
In the basis obtained through $\theta$, the formula in the
proof of Proposition~\ref{prop:split-descents} gives, for the
Tate representation $\rho_G$ of $G$,
\[
      \rho_G(g)
      =z_C(d\nu(g))\chi_+(g)
      =N^{\nu(g)}\chi_+(g),
      \qquad g\in G_{K_0},
\]
where powers of $N$ are taken continuously.
These operators commute, and
$\chi_+(\Frob_{K_0})=1$ by
Theorem~\ref{thm:split-torsion}. Thus $\Frob_{K_0}$ acts
by $N$, proving (1).

Every geometric endomorphism is defined over $\cO_L$ for
some finite extension $L/K_0$. If $e$ is the residue degree
of $L/K_0$, then $L/\mathbf Q_{p^{ed}}$ and $L\Qcur/\Qcur$ are
totally ramified, and $L\cap\Qcur=\mathbf Q_{p^{ed}}$.
By \cite[Lemma~3.7.6]{CCO}, applied to $G[p^\infty]$ as in the paragraph preceding Proposition~\ref{prop:split-descents}, every
element of $\End_{\cO_L}(G)$ is defined over $\cO_{\Qcur}$, hence
over $\cO_L\cap\cO_{\Qcur}=\mathbf Z_{p^{ed}}$. Thus
\[
      \End_{\cO_L}(G)
      =\End_{\mathbf Z_{p^{ed}}}(G)
      =\{f_A:A\in R_e\}.
\]
Consequently,
\[
      \End_{\cO_{\bQp}}(G)
      =\bigcup_{e\ge1}\{f_A:A\in R_e\}.
\]

If $N^k$ is scalar, then $R_k=M_2(\cO_0)$, so the geometric
endomorphism ring is $M_2(\cO_0)$ and all its elements are
defined over $\mathbf Z_{p^{kd}}$. This proves (2).
Otherwise, Cayley--Hamilton gives, for every $e\ge1$,
\[
      N^e=a_eI_2+b_eN,
      \qquad a_e,b_e\in\cO_0,\quad b_e\ne0.
\]
A matrix therefore commutes with $N^e$ if and only if it
commutes with $N$. Thus $R_e=R$ for every $e$, and
\[
      \End_{\cO_{\bQp}}(G)
      =\End_{\cO_0}(G)\simeq R,
\]
proving (3).

In case (2), multiplication on the free rank-two
$\cO_0$-module $\cO$ gives an embedding
$\cO\hookrightarrow M_2(\cO_0)$, hence integral CM.
In case (3), the commutant of the nonscalar $2\times2$
matrix $N$ in $M_2(K_0)$ is $K_0[N]$. Thus
$R[1/p]=K_0[N]$ has dimension $2d$ over $\Qp$.
An embedding $\iota\colon\cO\hookrightarrow R$ therefore
extends to an isomorphism $K\simeq R[1/p]$.
Its image $\iota(\cO)$ is the maximal order of this field.
Since $R$ is finite over $\Zp$, all its elements are integral,
so $R\subseteq\iota(\cO)$ and hence $R=\iota(\cO)$.
Conversely, an isomorphism $R\simeq\cO$ supplies the required
CM action.

Finally, suppose that $G$ has CM type
$\{\id,\sigma^r\}$ after relabelling. Since $G$ and
$F^{\mathrm{sp}}$ become isomorphic over $\cO_{\Qcur}$,
Remark~\ref{rem:vht} and Proposition~\ref{prop:split} give
\[
      \{r,2d-r\}
      =\vht(G)
      =\vht(F^{\mathrm{sp}})
      =\{d,d\}.
\]
Thus $r=d$, as asserted.
\end{proof}

The description of the Tate representation in the preceding
proof also determines the torsion fields of these forms.

\begin{proposition}\label{prop:split-torsion-forms}
Let $G$ and $N$ be as in Proposition~\ref{prop:split-CM}.
Let $L$ be $K_0$ or $K$, and put $e=[L:K_0]$.
For every $n\ge1$, the group
$\Gal\bigl(L(G[p^n])/L\bigr)$ is isomorphic to the subgroup
of $\mathrm{GL}_2(\cO_0/p^n\cO_0)$ generated by the scalar
subgroup
\[
      \{aI_2:a\in(\cO_0/p^n\cO_0)^\times\}
\]
and the reduction of $N^e$. Under this isomorphism, the
inertia subgroup corresponds to the scalar subgroup.
Consequently, $L(G[p^n])/L$ is totally ramified if and
only if $N^e$ is scalar modulo $p^n$. For $G=F^{\mathrm{sp}}$
one may take $N=\operatorname{diag}(1,-1)$.
\end{proposition}

\begin{proof}
Let $\nu_L\colon G_L\to\widehat{\mathbf Z}$ be the unramified
quotient, with arithmetic Frobenius corresponding to $1$.
Since $L/K_0$ is unramified of degree $e$, the formula in
the proof of Proposition~\ref{prop:split-CM} gives, in a
suitable $\cO_0$-basis of $T_pG$,
\[
      \rho_G(g)=N^{e\,\nu_L(g)}\chi_+(g),
      \qquad g\in G_L,
\]
where $\chi_+(g)$ acts as a scalar and powers of $N$ are
taken continuously.

By Theorem~\ref{thm:split-torsion} and
\cite[Theorem~2]{LT}, the character $\chi_+$ maps
$I_{K_0}$ onto $\cO_0^\times$. Since $L/K_0$ is
unramified, $I_L=I_{K_0}$. On inertia the displayed
formula therefore gives
\[
      \rho_G(I_L)=\{aI_2:a\in\cO_0^\times\}.
\]
Choose $g\in G_L$ with $\nu_L(g)=1$. Then
$\rho_G(g)=N^e\chi_+(g)$, and the scalar matrix
$\chi_+(g)^{-1}I_2$ belongs to $\rho_G(I_L)$.
Hence $N^e$ belongs to $\rho_G(G_L)$.

Modulo $p^n$, the matrix $N^e$ has finite order, so its
continuous powers belong to the cyclic group it generates.
The displayed formula and the preceding inclusions therefore
show that the image of $G_L$ modulo $p^n$ is exactly the
subgroup generated by the scalar units and the reduction
of $N^e$. The image of inertia is the scalar subgroup.

Since
\[
      G[p^n](\bQp)\simeq T_pG/p^nT_pG,
\]
the field $L(G[p^n])$ is the fixed field of the kernel of
this action modulo $p^n$. Its Galois group and inertia
subgroup are therefore the images just described.
The extension is totally ramified if and only if these
two images coincide, equivalently if $N^e$ is scalar
modulo $p^n$.

For $F^{\mathrm{sp}}$, Proposition~\ref{prop:split-descents}
gives $C=\operatorname{diag}(1,u)$ with
$N_{K_0/\Qp}(u)=-1$. Thus
$N=\operatorname{diag}(1,-1)$ and $N^2=I_2$, in agreement
with Theorem~\ref{thm:split-torsion}.
\end{proof}

\begin{proposition}\label{prop:split-explicit}
Let $C\in\mathrm{GL}_2(\cO_0)$. There is $g\in\mathrm{GL}_2(\cO_{\Qcur})$
with $\sigma(g)=gC$; for every such $g$, the matrix $y=\sigma^d(g)g^{-1}$
lies in $\mathrm{GL}_2(\Zp)$ and is conjugate to $z_C(d)$ over
$\cO_{\Qcur}$. The map $C\mapsto y$ induces a bijection from the set
of classes of Proposition~\ref{prop:split-descents} onto the set of
conjugacy classes of $\mathrm{GL}_2(\Zp)$. The class corresponding to
$y$ is that of the formal group $H_y$ over $\Zp$ with logarithm
\[
      \Lambda_y=\sum_{k\ge0}p^{-k}\,y^{-k}\,\mathbf X^{[dk]}.
\]
In particular $H_{I_2}=F_+\times F_+$ and $H_J=F^{\mathrm{sp}}$.
\end{proposition}

\begin{proof}
By Lang's theorem and successive approximation, the map
$g\mapsto g^{-1}\sigma^s(g)$ is surjective on
$\mathrm{GL}_2(\cO_{\Qcur})$ for every $s\ge1$;
see \cite{Lang} and \cite[\S1]{Kottwitz}.
Indeed, Lang's theorem gives a solution modulo $p$.
Multiplying an approximate solution on the left by
$I_2+p^mX$, the passage from a solution modulo $p^m$ to
one modulo $p^{m+1}$ reduces to equations
$x^{p^s}-x=b$ over $\overline{\mathbf F}_p$, which always have
solutions. Completeness then gives the required matrix.

Let $C\in\mathrm{GL}_2(\cO_0)$, and choose
$g\in\mathrm{GL}_2(\cO_{\Qcur})$ with $\sigma(g)=gC$.
Put
\[
      N=z_C(d)=C\sigma_0(C)\cdots\sigma_0^{d-1}(C).
\]
Iteration gives $\sigma^d(g)=gN$, and hence
\[
      y=\sigma^d(g)g^{-1}=gNg^{-1}.
\]
Since $\sigma^d(C)=C$, one has
\[
      \sigma(y)
      =\sigma^d(gC)(gC)^{-1}
      =\sigma^d(g)g^{-1}=y.
\]
The fixed ring $\cO_{\Qcur}^{\sigma=1}=\Zp$ therefore
gives $y\in\mathrm{GL}_2(\Zp)$.

If $g'$ is another choice for the same $C$, then
$A=g'g^{-1}$ is fixed by $\sigma$, so
$A\in\mathrm{GL}_2(\Zp)$, and the resulting matrix is
$AyA^{-1}$. If $C$ is replaced by
$C'=B^{-1}C\sigma_0(B)$ with
$B\in\mathrm{GL}_2(\cO_0)$, one may take $g'=gB$;
since $\sigma^d(B)=B$, this leaves $y$ unchanged.
Thus the conjugacy class of $y$ depends only on the
class of $C$ in Proposition~\ref{prop:split-descents}.

To prove injectivity, suppose that $C_1,C_2$ give
conjugate matrices. After multiplying one of the chosen
$g_i$ on the left by an element of $\mathrm{GL}_2(\Zp)$,
one may suppose that their matrices are equal to $y$.
Then $\sigma^d(g_i)=yg_i$, so
\[
      B=g_1^{-1}g_2\in\mathrm{GL}_2(\cO_0),
      \qquad C_2=B^{-1}C_1\sigma_0(B),
\]
where the first assertion follows from $\sigma^d(B)=B$.
For surjectivity, let $y\in\mathrm{GL}_2(\Zp)$.
Applying the preceding Lang argument to $\sigma^d$ and
$y^{-1}$, and inverting the resulting matrix, gives
$g\in\mathrm{GL}_2(\cO_{\Qcur})$ with
$\sigma^d(g)=yg$. Put $C=g^{-1}\sigma(g)$. Then
\[
      \sigma^d(C)
      =(yg)^{-1}\sigma(yg)
      =g^{-1}\sigma(g)=C,
\]
so $C\in\mathrm{GL}_2(\cO_0)$ and its associated matrix
is $y$. This proves the claimed bijection.

This correspondence is an integral analogue of the norm
map in Shintani descent \cite[\S1.1]{Deshpande}.
For $\mathrm{GL}_1$, with $\cO$ and $h$ in place of
$\cO_0$ and $d$, it gives
\[
      y=C\sigma(C)\cdots\sigma^{h-1}(C)
       =N_{K/\Qp}(C),
\]
recovering Proposition~\ref{prop:descent-classes}.

The formal group corresponding to $y$ is constructed as follows.
For $y\in\mathrm{GL}_2(\Zp)$, let $\Lambda_y$ be the
normalized solution of
\[
      \Lambda_y
      =\mathbf X+\frac1p\,y^{-1}\Lambda_y^{[d]},
      \qquad \mathbf X=\begin{pmatrix}X\\ Y\end{pmatrix}.
\]
Explicitly,
\[
      \Lambda_y(\mathbf X)
      =\sum_{k\ge0}\frac1{p^k}\,y^{-k}
         \begin{pmatrix}X^{p^{dk}}\\ Y^{p^{dk}}\end{pmatrix}.
\]
The multidimensional functional-equation lemma
\cite[Lemma~2.3, (2.5)]{HazFEL} shows that
\[
      H_y(\mathbf X,\mathbf Y)
      =\Lambda_y^{-1}
         \bigl(\Lambda_y(\mathbf X)+\Lambda_y(\mathbf Y)\bigr)
\]
is a formal group law over $\Zp$.

Choose $g\in\mathrm{GL}_2(\cO_{\Qcur})$ with
$\sigma^d(g)=yg$, and put $M=g\Lambda_{I_2}$.
Since $\Lambda_{I_2}$ has coefficients in $\Qp$,
\[
      M-\frac1p\,y^{-1}\varphi^d(M)^{[d]}
      =g\left(\Lambda_{I_2}
                -\frac1p\Lambda_{I_2}^{[d]}\right)
      =g\mathbf X.
\]
Thus $M$ and $\Lambda_y$ satisfy functional equations
with the same operator. Applying
\cite[Lemma~2.3, (2.6)]{HazFEL} over $\cO_{\Qcur}$
gives an integral homomorphism
\[
      \theta=\Lambda_y^{-1}\circ(g\Lambda_{I_2})
      \colon H_{I_2}\longrightarrow H_y.
\]
Its linear term is $g$, so its formal inverse is also
integral. Hence $\theta$ is an isomorphism over
$\cO_{\Qcur}$. Moreover,
\[
      \theta^{-1}\circ\varphi(\theta)
      =\Lambda_{I_2}^{-1}\circ(C\Lambda_{I_2}),
      \qquad C=g^{-1}\sigma(g).
\]
Under the matrix identification of the endomorphism ring
of $H_{I_2}=F_+\times F_+$, this is the automorphism $C$.
The class of $H_y$ therefore corresponds to $y$.
Consequently every form in
Proposition~\ref{prop:split-descents} is isomorphic over
$\Zp$ to some $H_y$, and
\[
      H_y\simeq_{\Zp}H_{y'}
      \quad\Longleftrightarrow\quad
      y\text{ and }y'\text{ are conjugate in }
      \mathrm{GL}_2(\Zp).
\]

Taking $y=I_2$ and $y=J$ in the functional equation gives
\[
      H_{I_2}=F_+\times F_+,
      \qquad H_J=F^{\mathrm{sp}}.
\]
Since $p$ is odd, $J$ is conjugate over $\Zp$ to
$\operatorname{diag}(1,-1)$. These two forms therefore
correspond respectively to the classes of $I_2$ and
$\operatorname{diag}(1,-1)$.
\end{proof}

\begin{remark}\label{rem:normal-form}
The conjugacy classes of $\mathrm{GL}_2(\Zp)$ admit the following
normal form; cf.\ \cite[Theorem~2.2]{AOPV}.
Put
\[
      t=\operatorname{tr}y,\qquad a=\det y,
      \qquad \Delta=t^2-4a.
\]
If $y$ is nonscalar, let $j\ge0$ be the largest integer
such that $y$ is scalar modulo $p^j$; set $j=\infty$
when $y$ is scalar. Since $p$ is odd, for finite $j$
one may write
\[
      y=\frac t2 I_2+p^jb,
      \qquad b\in M_2(\Zp),\quad \operatorname{tr}b=0.
\]
The reduction of $b$ is nonscalar, hence has a cyclic
vector. Lifting this vector gives $v\in\Zp^2$ such
that $(v,bv)$ is a basis. Cayley--Hamilton gives
$b^2=\Delta/(4p^{2j})\,I_2$, so in this basis $y$ has
matrix
\[
      \begin{pmatrix}
        t/2 & \Delta/(4p^j)\\
        p^j & t/2
      \end{pmatrix}.
\]
Thus $t$, $a$ and $j$ determine the conjugacy class.
Conversely, for fixed $t$ and $a\in\Zp^\times$, the
displayed matrix realizes every finite $j\ge0$ with
$2j\le v_p(\Delta)$. When $\Delta=0$, there is in
addition the scalar class $(t/2)I_2$, with $j=\infty$.
It follows that the characteristic polynomial determines
the conjugacy class if and only if $v_p(\Delta)\le1$.

In particular, if $\operatorname{tr}y=0$, then
$\Delta=-4\det y$ is a unit, so $j=0$ and the class is
determined by $\varepsilon=-\det y\in\Zp^\times$.
It is represented by
\[
      y_\varepsilon=
      \begin{pmatrix}0&1\\ \varepsilon&0\end{pmatrix}.
\]
The functional equation for $H_{y_\varepsilon}$ is
\[
      \Lambda_1=X+\frac{\varepsilon^{-1}}p
                            \Lambda_2^{[d]},
      \qquad
      \Lambda_2=Y+\frac1p\Lambda_1^{[d]}.
\]
Thus the equal-height analogue of \eqref{eq:twisted-rec}
represents exactly the classes of trace zero.

Finally, these invariants can be read from Frobenius,
as in Lemma~\ref{lem:rho-frob-eps}.
Let $G$ have class $C$, with associated matrices $N$ and
$y=gNg^{-1}$ as above. By
Proposition~\ref{prop:split-CM}(1), $\Frob_{K_0}$ acts
on the free $\cO_0$-module $T_pG$ by $N$ in a suitable
basis. In particular,
\[
      \operatorname{tr}N=\operatorname{tr}y,\qquad
      \det N=\det y=N_{K_0/\Qp}(\det C).
\]
Integral conjugacy over $\cO_{\Qcur}$ also preserves
the condition of being scalar modulo $p^m$. More
explicitly, since $2$ is a unit, this condition is
equivalent to divisibility of the traceless part, and
\[
      y-\frac t2 I_2\in p^mM_2(\Zp)
      \quad\Longleftrightarrow\quad
      N-\frac t2 I_2\in p^mM_2(\cO_0).
\]
Hence the isomorphism class of $G$ over $\Zp$ is
determined by the trace and determinant of
$\Frob_{K_0}$ on $T_pG$, together with the largest
$j$ for which it acts by a scalar on $T_pG/p^jT_pG$,
with $j=\infty$ when its action on $T_pG$ is scalar.
\end{remark}

\begin{corollary}\label{cor:split-CM}
Let $G$ be a form classified in
Proposition~\ref{prop:split-descents}, and let
$y\in\mathrm{GL}_2(\Zp)$ represent the corresponding
conjugacy class in Proposition~\ref{prop:split-explicit}.
With $t$, $a$, $\Delta$ and $j$ as in Remark~\ref{rem:normal-form},
$G$ has integral CM by $\cO$ if and only if at least
one of the following conditions holds:

\begin{enumerate}
\item $y$ is scalar;
\item $t^2=(2+\zeta+\zeta^{-1})a$ for a root of unity
      $\zeta\in\bQp$ with $\zeta\ne1$;
\item $y$ is nonscalar, $d$ is odd, and
      $\Delta=p^{2j}u$ for a nonsquare unit
      $u\in\Zp^\times$.
\end{enumerate}
In case (2), one has
$\zeta\in\mu_{p-1}\cup\mu_{p+1}$, or $p=3$ and
$\zeta\in\mu_6$. Moreover, $j=0$ and the conjugacy
class of $y$ is determined by its characteristic
polynomial.

The condition on $\Delta$ in (3) is equivalent to
$y$ being conjugate over $\Zp$ to the matrix of
multiplication by some
$\alpha\in\mathbf Z_{p^2}^\times\smallsetminus\Zp$
on $\mathbf Z_{p^2}$.

If (1) or (2) holds, then
\[
      \End_{\cO_{\bQp}}(G)\simeq M_2(\cO_0).
\]
If (3) holds and (2) does not, then
\[
      \End_{\cO_{\bQp}}(G)
      =\End_{\cO_0}(G)\simeq\cO.
\]
\end{corollary}

\begin{proof}
Choose a representative $C$ of the class of $G$, put
$N=z_C(d)$, and let $R$ be its commutant in
$M_2(\cO_0)$. By Proposition~\ref{prop:split-explicit},
\[
      y=gNg^{-1}
      \qquad\text{for some }
      g\in\mathrm{GL}_2(\cO_{\Qcur}).
\]
Thus a positive power of $N$ is scalar if and only if
a positive power of $y$ is scalar. By
Proposition~\ref{prop:split-CM}, $G$ has integral CM
by $\cO$ if and only if this holds or $R\simeq\cO$.

Let $\alpha,\beta$ be the eigenvalues of $y$.
They are integral and their product is the unit $a$,
so both are units. If $y^k=cI_2$ for some $k\ge1$,
its minimal polynomial divides $T^k-c$, which is
separable in characteristic zero. Hence $y$ is
semisimple. If $\alpha=\beta$, then $y$ is scalar.
Otherwise $\zeta=\alpha/\beta\ne1$ is a root of unity
and
\[
      \frac{t^2}{a}
      =\frac{(\alpha+\beta)^2}{\alpha\beta}
      =2+\zeta+\zeta^{-1}.
\]
Conversely, condition (2) implies
$\alpha/\beta\in\{\zeta,\zeta^{-1}\}$.
The eigenvalues are therefore distinct, and if $k$
is the order of $\zeta$, then $y^k$ is scalar.
This proves that a positive power of $y$ is scalar
exactly when (1) or (2) holds.

The possible roots of unity in (2) are determined as follows.
After interchanging $\alpha$ and $\beta$ if necessary,
one may suppose that $\zeta=\alpha/\beta$.
If $\alpha\in\Qp$, then $\beta\in\Qp$ and
$\zeta\in\mu_{p-1}$. Otherwise
$E=\Qp(\alpha)$ is quadratic, $\beta$ is the conjugate
of $\alpha$, and $N_{E/\Qp}(\zeta)=1$.
If $E/\Qp$ is unramified, its roots of unity form
$\mu_{p^2-1}$, and its nontrivial automorphism sends
$\zeta$ to $\zeta^p$. Thus $\zeta^{p+1}=1$.

If $E/\Qp$ is ramified, the prime-to-$p$ part of
$\zeta$ lies in $\mu_{p-1}$. Its norm is its square,
so this part is $\pm1$. A nontrivial $p$-power part
can occur only when $p=3$, and then it has order $3$:
indeed,
\[
      [\Qp(\mu_{p^r}):\Qp]=p^{r-1}(p-1),
\]
which must divide $2$. In that case
$E=\mathbf Q_3(\sqrt{-3})$ and its roots of unity
form $\mu_6$. This gives the asserted possibilities.

Moreover,
\[
      \Delta=(\alpha-\beta)^2
             =\beta^2(\zeta-1)^2.
\]
For the roots of unity just listed, $\zeta-1$ is a
unit unless $p=3$ and $\zeta$ has order $3$.
In the latter case
$(\zeta-1)^2=-3\zeta$, so $v_p(\Delta)=1$.
Thus $v_p(\Delta)\le1$ in every case.
Since $2j\le v_p(\Delta)$, one has $j=0$;
Remark~\ref{rem:normal-form} then shows that the
characteristic polynomial determines the conjugacy
class of $y$.

It remains to determine when $R\simeq\cO$ for
nonscalar $y$. Write
\[
      b=p^{-j}\left(y-\frac t2I_2\right),
      \qquad
      b_0=p^{-j}\left(N-\frac t2I_2\right)=g^{-1}bg.
\]
By Remark~\ref{rem:normal-form}, $b\in M_2(\Zp)$
and $b_0\in M_2(\cO_0)$, and both are nonscalar
modulo $p$. They have the same characteristic
polynomial
\[
      P(T)=T^2-\frac{\Delta}{4p^{2j}}.
\]
Both matrices have a cyclic vector. An operator
commuting with $b_0$ is determined by its value on
such a vector $v$: if that value is $rv+sb_0v$,
the operator is $rI_2+sb_0$. Consequently,
\[
      R=\cO_0[b_0]\simeq\cO_0[T]/(P).
\]
The same argument identifies the commutant of $y$
in $M_2(\Zp)$ with $\Zp[b]\simeq\Zp[T]/(P)$.

The ring $\cO_0[T]/(P)$ is isomorphic to $\cO$ if
and only if the reduction of $P$ is irreducible over
$\mathbf F_{p^d}$. Indeed, irreducibility gives the
ring of integers of the unramified quadratic extension
of $K_0$; conversely, an isomorphism with $\cO$ forces
the reduction to be the field $\mathbf F_{p^{2d}}$.
Since $p$ is odd, this is equivalent to
$\Delta/p^{2j}$ being a unit whose reduction is a
nonsquare in $\mathbf F_{p^d}$.
An irreducible quadratic over $\Fp$ remains irreducible
over $\mathbf F_{p^d}$ exactly when $d$ is odd.
Thus $R\simeq\cO$ is equivalent to (3).
Together with Proposition~\ref{prop:split-CM}, this
proves the CM criterion.

Finally, suppose that $\Delta/p^{2j}$ is a nonsquare
unit in $\Zp$. Then
\[
      S=\Zp[b]\simeq\mathbf Z_{p^2}.
\]
A cyclic vector for $b$ identifies $\Zp^2$ with the
free rank-one $S$-module $S$. Under this identification,
$y=(t/2)I_2+p^jb$ acts by multiplication by a unit
$\alpha\in\mathbf Z_{p^2}\smallsetminus\Zp$.
Conversely, multiplication by such an $\alpha$ has
commutant $\mathbf Z_{p^2}$, since
$\Qp(\alpha)=\mathbf Q_{p^2}$.
Comparing this with the description
$\Zp[T]/(P)$ of the commutant shows that the reduction
of $P$ is irreducible, so $\Delta/p^{2j}$ is a
nonsquare unit. This proves the stated description
of the matrices in (3).

The assertions about the geometric endomorphism rings
now follow from Proposition~\ref{prop:split-CM}(2)--(3).
\end{proof}

For $\varepsilon\in\Zp^\times$, the equal-height
specialization of \eqref{eq:twisted-rec}, obtained by
setting $h_1=h_2=d$, gives the group $H_{y_\varepsilon}$
of Proposition~\ref{prop:split-explicit}, where
\[
      y_\varepsilon=
      \begin{pmatrix}0&1\\ \varepsilon&0\end{pmatrix},
      \qquad y_\varepsilon^2=\varepsilon I_2.
\]
These matrices satisfy condition (2) of
Corollary~\ref{cor:split-CM} with $\zeta=-1$.
Thus each of these groups has integral CM by $\cO$.

\begin{corollary}\label{cor:complete-classification}
Every two-dimensional formal group of height $h$ over
$\Zp$ with integral CM by $\cO$ is isomorphic over
$\Zp$ to a group in one of the following families:
\begin{enumerate}
\item $F_{r,\varepsilon}$, with $1\le r<h/2$ and
      $\varepsilon\in\Zp^\times$;
\item if $h=2d$, the groups $H_y$ of
      Proposition~\ref{prop:split-explicit}, with
      $y\in\mathrm{GL}_2(\Zp)$ satisfying the CM
      criterion of Corollary~\ref{cor:split-CM}.
\end{enumerate}
In (1), $r$ and $\varepsilon$ are unique. In (2), the
conjugacy class of $y$ in $\mathrm{GL}_2(\Zp)$ is unique.
The two families are disjoint, and every group listed
has integral CM by $\cO$.
\end{corollary}

\begin{proof}
Let $G$ have integral CM by $\cO$. After relabelling
the CM action, its type is $\{\id,\sigma^r\}$ with
$1\le r\le h/2$. By Remark~\ref{rem:vht},
\[
      \vht(G)=\{r,h-r\}.
\]
If $r<h/2$, Theorem~\ref{thm:underlying-classification}
gives $G\simeq_{\Zp}F_{r,\varepsilon}$, with $r$ and
$\varepsilon$ unique.

If $r=h/2$, write $h=2d$. By
Theorem~\ref{thm:CCO-geometric}, $G$ becomes isomorphic
to $F^{\mathrm{sp}}$ over the ring of integers of a
finite totally ramified extension of $\Qcur$.
By \cite[Lemma~3.7.6]{CCO}, this isomorphism descends
to $\cO_{\Qcur}$. Thus $G$ is one of the forms
classified in Proposition~\ref{prop:split-descents}.
Proposition~\ref{prop:split-explicit} gives
$G\simeq_{\Zp}H_y$, with the conjugacy class of $y$
unique, and Corollary~\ref{cor:split-CM} gives the
required condition on $y$.

The vector heights distinguish the two families.
Finally, Theorem~\ref{thm:sparse} and
Corollary~\ref{cor:split-CM} show that every group
listed has integral CM by $\cO$.
\end{proof}

\begin{remark}\label{rem:scope}
The classification for CM types with trivial stabilizer
does not require $h_1$ and $h_2$ to be coprime.
The order of $\sigma^{h_1}$ is
$h/\gcd(h_1,h_2)$, and Proposition~\ref{prop:H-structure}
describes the resulting tame kernel and the rank of
the wild part. The assumption that $p$ is odd is used
in the principal-unit calculation, in the integral
splitting of Proposition~\ref{prop:split}, and in the
discriminant criterion of Corollary~\ref{cor:split-CM}.
The case $p=2$ is not considered here.

Remarks~\ref{rem:general-rigidity} and
\ref{rem:general-descent} give versions of rigidity
and descent over finite extensions $E/\Qp$ and in
higher dimension, under the hypotheses stated there.
The explicit representatives and the torsion-field
calculations in this paper concern the case
$E=\Qp$ and dimension two.

The distinction between the two cases is intrinsic.
For a CM type with trivial stabilizer, the reflex
image generates $K$ over $\Qp$ and forces the
geometric endomorphism algebra to be $K$.
For equal height, the reflex image is contained in
$K_0$, and the endomorphism algebra over
$\cO_{\Qcur}$ is $M_2(K_0)$.
The corresponding descent takes values in
$\cO^\times$ and $\mathrm{GL}_2(\cO_0)$, respectively.
In the equal-height case, the geometric endomorphism
algebra is determined by the powers of $z_C(d)$
(Proposition~\ref{prop:split-CM}). For a group with
integral CM by $\cO$, it is $M_2(K_0)$ or $K$;
the latter possibility occurs only when $d$ is odd
(Corollary~\ref{cor:split-CM}).
\end{remark}

\section*{Acknowledgements}
The last author would like to express his sincere gratitude to the Simion Stoilow Institute of Mathematics of the Romanian Academy (IMAR) for hosting him as a Bitdefender Postdoctoral Fellow, where the preliminary ideas leading to this work were developed. The last author also thanks the Department of Mathematics at Nagaland University for its hospitality during his tenure as a faculty member, during which part of this collaboration took place. The work of the first three authors was partially supported by the
project ``Group schemes, root systems, and related representations''
funded by the European Union -- NextGenerationEU through Romania's
National Recovery and Resilience Plan (PNRR) call no.
PNRR-III-C9-2023-I8, Project CF159/31.07.2023, coordinated by the
Ministry of Research, Innovation and Digitalization (MCID) of Romania.

\end{document}